\documentclass[11pt]{amsart}
\usepackage{latexsym, graphicx, epsfig, amsmath, amsfonts,amssymb}
\usepackage{multirow}
 \usepackage{diagbox}
 \usepackage{enumitem}
\usepackage{color}
 \usepackage[percent]{overpic}
 \usepackage{mathrsfs}
\usepackage{algorithm}
\usepackage{algorithmicx}
\usepackage{algpseudocode}
\floatname{algorithm}{Algorithm}
\usepackage{threeparttable}
\usepackage{booktabs}
\usepackage{hyperref}
\usepackage{amsmath}
\usepackage{extarrows}
\usepackage{booktabs}     % 专业三线表
\usepackage{siunitx}      % 数值对齐（可选，但强烈推荐）
\usepackage{amssymb}
\usepackage[T1]{fontenc}
\usepackage{epstopdf,mathtools,bbm}
\usepackage[left=1.25in,right=1.25in,top=1in]{geometry}

\usepackage{tikz}
\usepackage{amsthm} 
\usepackage{booktabs,tabularx,array}
\usepackage{ragged2e} % 可选：让 X 列左对齐更好看
\newcolumntype{L}{>{$}l<{$}} % math-mode, left aligned (Symbol)
\newcolumntype{Y}{>{\RaggedRight\arraybackslash}X} % left aligned, auto-wrapping (Meaning)
\newcolumntype{M}{>{$}c<{$}} % math-mode, centered (Symbol)
\usepackage{caption} % 关键：关闭兼容模式
\usepackage{subcaption}
\DeclareCaptionLabelFormat{subfiglabel}{#1~(#2)} % 如 Fig. 8 (a)
\usepackage{cite}

\usepackage{soul}

\newcounter{Rownumber} 

\newtheorem{lemma}{Lemma}[section]
\newtheorem{theorem}{Theorem}[section]
\newtheorem{definition}{Definition}[section]

\theoremstyle{definition}
\newtheorem{example}[theorem]{Example}
\theoremstyle{plain}

\newtheorem{remark}{Remark}
\newtheorem{Proposition}{Proposition}[section]
\newtheorem{Corollary}{Corollary}[section]
\makeatletter

\newtheoremstyle{condstyle}%
  {\abovedisplayskip}{\belowdisplayskip}% ← 关键：像公式一样的上下间距
  {}% body font
  {}% indent
  {\bfseries}% head font
  {}% head punctuation（不自动加点）
  {0.5em}% space after head
  {\thmname{#1}\ \thmnumber{#2.}\thmnote{\ \textnormal{(#3)}}}

\theoremstyle{condstyle}

\theoremstyle{plain} % 用完切回去，避免影响后面的 theorem/lemma
\title{Bayesian Recovery of Obstacle Geometry and  Source Intensity from Passive Correlation Data}

  \author{zhiqi sun}
  \thanks{School of Mathematical Sciences, Shanghai Jiao Tong University, Shanghai 200240, People's Republic of China. Email: sunzhq1016@sjtu.edu.cn}

  \author{yiwen lin}
 \thanks{School of Mathematical Sciences, Shanghai Jiao Tong University, Shanghai 200240,   People's Republic of China. Email: linyiwen@sjtu.edu.cn}


\begin{document}
\graphicspath{figures/}
\setstcolor{red}  
\maketitle

\begin{abstract}
We investigate the joint  recovery of the sound-soft obstacle and spatially varying random-source intensity from passive near-field correlations within a Bayesian framework. When the unknown source intensity is position-dependent, classical Helmholtz--Kirchhoff-based methods relying on spatially uniform random illumination are no longer applicable. In this work, we  construct the likelihood directly from the correlation forward map, which depends on both obstacle geometry and source intensity. A Whittle--Mat\'ern-type Gaussian shape prior is introduced  to allow greater flexibility in low-frequency shape variations, while a hierarchical Gaussian model is adopted for the source intensity. The observation model employs a Gaussian likelihood with a data-driven covariance accounting for statistical fluctuations in finite-sample correlation observations. To simplify joint posterior inference, we exploit the linearity of the correlation map in source intensity and analytically marginalize the source coefficients, reducing the sampling dimension while allowing subsequent Gaussian posterior sampling after each update to preserve posterior information about the  intensity. Building on this  marginalization, we develop a Hessian-informed MCMC method
incorporating local posterior curvature to enable more efficient shape updates. We further establish prior regularity, posterior well-posedness and Hellinger stability under perturbations in the observed correlations, error covariance and source-prior calibration scale. 
Numerical experiments in two and three dimensions demonstrate effective reconstruction and uncertainty quantification for both unknowns, i.e., obstacle geometry and spatially varying source intensity, together with substantial improvements in sampling efficiency.

\end{abstract}

% \begin{keyword}
% %Physics-Informed Neural Networks,  failure probability, adaptive sampling, deep learning.
% inverse passive scattering, 
% \end{keyword}

\pagestyle{myheadings}
\thispagestyle{plain}
\markboth{}
{Bayesian Recovery of Obstacle Geometry and  Source Intensity from Passive Correlation Data}

\section{Introduction}

Passive inverse scattering problems have attracted increasing attention in recent years and have found important applications in seismology \cite{shapiro2005high}, oceanography \cite{siderius2010adaptive} and medical elastography \cite{gallot2011passive}. Compared with the classical \emph{active} imaging setting, \emph{passive} inverse scattering is more challenging due to the presence of uncontrolled random sources. As pointed out  in \cite{garnier2016passive,gouedard2008cross}, cross-correlations of random wave fields will play a central role in passive imaging, providing a means of extracting useful information from the corresponding measurements.

For obstacle reconstruction in passive scattering, several approaches exploit the Helmholtz--Kirchhoff identity to recover geometric information from correlation measurements \cite{Garnier2023,Garnier2024,YinYan2024}. A related linear sampling approach for passive time-domain measurements was developed in \cite{Liu2026}. These studies typically rely on the assumption of spatially uniform random illumination, which may not hold in practical passive imaging settings \cite{dutheil2026full}. Hohage and Liu \cite{hohage2025passive} considered a more general passive scattering model that allows for spatially varying source intensity. They established uniqueness for the simultaneous recovery of obstacle geometry and source intensity from near-field correlations and developed deterministic reconstruction methods.

In practice, the correlations are typically estimated from finitely many noisy wavefield measurements and are therefore subject to statistical fluctuations. Since variations in obstacle geometry and source intensity may have similar effects on the correlation measurements, a natural question is how to quantify reconstruction uncertainty from finite and noisy data in the presence of such coupling. Bayesian inference provides a general framework for reconstruction and uncertainty quantification \cite{Carpio2020} and has been widely studied in \emph{active} inverse obstacle scattering \cite{Li2020,Yang2020,Fan2025,Huang2025,Gao2023}. Related work in \emph{active} scattering has also considered the simultaneous recovery of obstacle geometry and point-source locations from Cauchy data  \cite{Zhang2024}. In the \emph{passive} setting, Aarset et al. \cite{aarset2026optimal} recently investigated Bayesian optimal experimental design for source imaging, focusing on minimizing posterior uncertainty in the source intensity for a given scattering configuration.  When the obstacle geometry is also unknown, uncertainty in either quantity needs to be characterized while accounting for its dependence on the other.

In this paper, we develop a Bayesian framework for jointly reconstructing obstacle geometry and spatially varying source intensity from passive near-field correlation data. For the obstacle geometry, we adopt a Whittle--Mat\'ern type Gaussian prior whose spectral structure allows greater flexibility in the low- and  intermediate-frequency modes while preserving the spectral decay required for boundary regularity. For  source intensity, we decompose it into an unknown constant background and spatial fluctuations, with the latter modeled as a Gaussian random field with an anisotropic squared-exponential covariance kernel and represented using nodal basis functions. A hierarchical Bayesian model is further adopted for the unknown background intensity and source covariance parameters, allowing their values and uncertainties to be inferred from the correlation data rather than fixed in advance.

% To incorporate the available measurements into the Bayesian formulation, we construct a Gaussian likelihood based on sample correlations obtained from finitely many noisy realizations of the wave field, with a data-driven error covariance accounting for their statistical fluctuations. To facilitate posterior inference, we exploit the linear dependence of the correlation map on the source intensity and the Gaussian structure of its prior to analytically marginalize the source coefficients, which yields a reduced posterior distribution involving only the obstacle geometry and source hyperparameters.
To account for fluctuations in finite-sample correlations,  we construct a Gaussian likelihood with a data-driven error covariance estimated from noisy wave-field realizations. Exploiting the linear dependence of the correlation map on the source intensity, we analytically marginalize the source coefficients to obtain a reduced posterior over obstacle geometry and source hyperparameters. Given the nonlinear dependence of the correlation forward map on obstacle geometry, we develop a Hessian-informed MCMC method that incorporates local posterior curvature into shape updates. The source coefficients are subsequently sampled directly from Gaussian posterior distributions with closed-form mean and covariance, allowing source uncertainty to be quantified without additional high-dimensional MCMC updates. We further establish prior regularity, together with the well-posedness and Hellinger stability of the full and marginalized posterior distributions. Numerical experiments in two and three dimensions demonstrate effective reconstruction and uncertainty quantification. Comparisons with standard pCN-MCMC and Gibbs sampling show the improvements in sampling efficiency achieved by Hessian-informed updates and Gaussian marginalization under comparable computational time budgets, respectively. To the best of our knowledge, Bayesian joint reconstruction of obstacles and spatially varying random-source intensities from passive near-field correlation data has not previously been investigated.  The main contributions of this work are summarized as follows:
\begin{itemize}
\item We develop a Bayesian framework for joint reconstruction and uncertainty quantification of obstacle geometry and spatially varying source intensity from passive near-field correlation data.

%\vspace{0.15cm}
\item We exploit the linearity of the correlation forward map in source intensity to separate source recovery from shape updates, reducing the sampling dimension without losing posterior information and achieving higher sampling efficiency than standard Gibbs sampling.
%\vspace{0.15cm}
\item We design a Hessian-informed MCMC method that incorporates local posterior curvature into shape updates, achieving higher effective sample sizes and improved convergence diagnostics than standard pCN-MCMC.
%\vspace{0.15cm}
\item We establish prior regularity and posterior well-posedness, and prove Hellinger stability under perturbations of the observed correlations, error covariance and source-prior calibration scale.
% \item Numerical experiments demonstrate the effectiveness of the method for different geometries with Gaussian and non-Gaussian perturbations. Further experiments with non-star-shaped random scatterers demonstrate its applicability to more complex geometries, including the recovery of the covariance structure of their boundary fluctuations.
% \vspace{0.15cm}
% \item .
% \vspace{0.15cm}
% \item .
 \end{itemize}
\vspace{0.25cm}

The remainder of this paper is organized as follows. \autoref{Problem formulation} introduces the forward scattering problem and the correlation measurement model. \autoref{Bayesian Inversion} establishes the Bayesian formulation, including prior construction, regularity analysis and the Gaussian likelihood. \autoref{Posterior inference and sampling} develops the posterior sampling methodology based on Gaussian marginalization and Hessian-informed MCMC. \autoref{theo} establishes the well-posedness and Hellinger stability of the posterior distributions. \autoref{Numerical_experiments} presents numerical experiments in two and three dimensions, followed by concluding remarks in \autoref{Concluding remarks}.

\section{Problem formulation}\label{Problem formulation}

\subsection{Passive scattering and correlation measurements}

\begin{figure}[htbp]
    \centering
    % Compact TikZ figure: requires \usepackage{tikz} only.
\begin{tikzpicture}[scale=0.72, transform shape, every node/.style={font=\small}]
  \definecolor{obstaclegray}{RGB}{231,231,231}
  \definecolor{sourcepink}{RGB}{252,237,237}
  \definecolor{sourcered}{RGB}{195,48,52}

  % Measurement curve and receiver positions
  \draw[black, dash pattern=on 3.0pt off 3.0pt, line width=0.78pt]
       (0,0) circle[radius=3.0];
  \foreach \angle in {18,54,90,128,166,202,238,270,310,346}{
      \fill[black] (\angle:3.0) circle[radius=2.15pt];
  }
  \node[anchor=east] at (-2.45,2.45) {$\Gamma$};
  \node[anchor=south west] at (54:3.0) {$x_i$};
  \node[anchor=north west] at (310:3.0) {$x_j$};

  % Distributed source: four separated, correctly centered wavefront sectors
  \begin{scope}[shift={(1.12,0.00)}]
    \foreach \radius/\mix/\thick in {0.90/62/0.85,1.13/43/0.75,1.36/26/0.66}{
       \draw[sourcered!\mix!white, line width=\thick pt]
          (48:\radius) arc[start angle=48,end angle=132,radius=\radius];
       \draw[sourcered!\mix!white, line width=\thick pt]
          (228:\radius) arc[start angle=228,end angle=312,radius=\radius];
       \draw[sourcered!\mix!white, line width=\thick pt]
          (-40:\radius) arc[start angle=-40,end angle=40,radius=\radius];
       \draw[sourcered!\mix!white, line width=\thick pt]
          (140:\radius) arc[start angle=140,end angle=220,radius=\radius];
    }
  \end{scope}

  % Sound-soft obstacle D: intentionally simple and smooth
  \filldraw[draw=black, fill=obstaclegray, line width=0.88pt]
     (-1.44,0.82)
       .. controls (-1.90,0.68) and (-2.00,0.01) .. (-1.81,-0.61)
       .. controls (-1.63,-1.03) and (-1.14,-1.07) .. (-0.77,-0.71)
       .. controls (-0.44,-0.32) and (-0.51,0.42) .. (-0.87,0.77)
       .. controls (-1.07,0.97) and (-1.25,0.97) .. (-1.44,0.82) -- cycle;
  \node at (-1.30,-0.06) {$D$};

  % Known source-support region Omega (no source dots)
  \filldraw[draw=sourcered, fill=sourcepink, line width=0.92pt]
       (1.12,0.00) ellipse[x radius=0.66,y radius=0.53,rotate=24];
  \node at (1.12,0.00) {$\Omega$};
\end{tikzpicture}
    \caption{Schematic illustration of the scattering configuration.}
    \label{fig:geometry}
\end{figure}
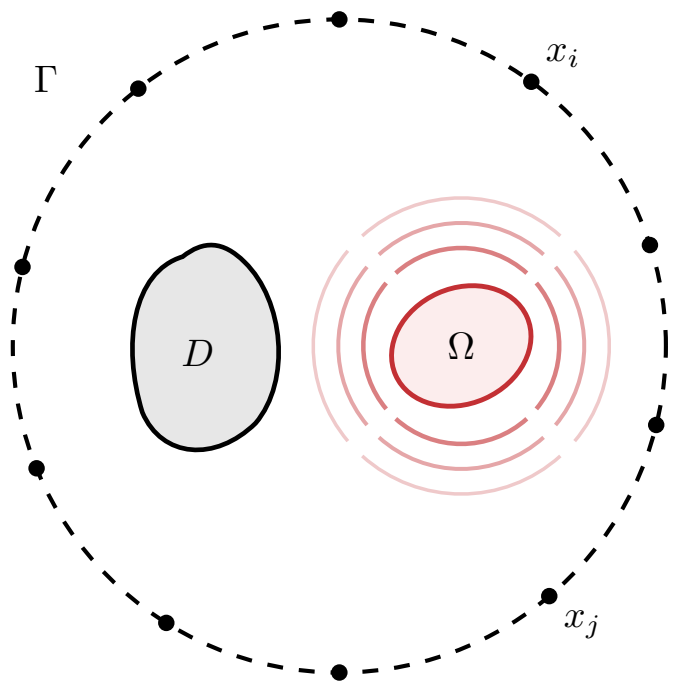

Let \(d\in\{2,3\}\) and  \(D\subset\mathbb R^d\) be a bounded sound-soft obstacle with smooth boundary and connected exterior. The random source is supported in a known bounded domain \(\Omega\subset\mathbb R^d\) with \(\overline D\cap\overline\Omega=\emptyset\). Measurements are collected on the boundary \(\Gamma\) of a bounded Lipschitz domain containing \(\overline D\cup\overline\Omega\) in its interior. The scattering configuration is illustrated in \autoref{fig:geometry}. 

For a fixed wavenumber \(k>0\), the incident field \(u^i\) generated by a source \(g\) satisfies
\[
-\Delta u^i-k^2u^i=g
\qquad\text{in }\mathbb R^d.
\]
The presence of the obstacle \(D\) gives rise to a scattered field \(u^s\) satisfying
\begin{equation}\label{all}
\begin{cases}
\Delta u^s+k^2u^s=0
&\text{in }\mathbb R^d\setminus\overline D,\\
u^s=-u^i
&\text{on }\partial D,\\
\displaystyle
\lim_{r\to\infty}r^{(d-1)/2}
\left(\partial_r u^s-\mathrm{i}ku^s\right)=0,
&r=|x|,
\end{cases}
\end{equation}
where \(\mathrm{i}=\sqrt{-1}\) and the Sommerfeld radiation condition holds uniformly in direction. The total field is given by \(u=u^i+u^s\).
Let \(\Phi_k(x,z)\) denote the outgoing fundamental solution of the Helmholtz equation which admits the form
\[
\Phi_k(x,z)=
\begin{cases}
\displaystyle\frac{i}{4}H_0^{(1)}(k|x-z|),&d=2,\\[6pt]
\displaystyle\frac{e^{ik|x-z|}}{4\pi|x-z|},&d=3,
\end{cases}
\]
where \(H_0^{(1)}\) denotes the Hankel function of the first kind of order zero. For the incident point-source field \(u^i(x)=\Phi_k(x,z)\) with \(z\in\Omega\), denote the corresponding scattered field \(u^s\) by \(G_D^s(x,z)\). The Dirichlet Green function associated with \(D\) is then defined as
$G_D(x,z)=\Phi_k(x,z)+G_D^s(x,z).$
Following \cite{dutheil2026full,aarset2026optimal,hohage2025passive}, we consider a centered complex Gaussian generalized random source \(g\) supported in \(\Omega\). Let \(X=L^2(\Omega)\). The covariance of \(g\) is characterized by a bounded, self-adjoint and  positive semidefinite operator \(\operatorname{Cov}(g)\in\mathcal L(X)\) satisfying
\[
\mathbb E\left[g(\varphi)\overline{g(\psi)}\right]
=
\left\langle \operatorname{Cov}(g)\varphi,\psi\right\rangle_X,
\qquad \varphi,\psi\in X.
\]
We assume that \(g\) is spatially uncorrelated, with covariance operator
\begin{equation}\label{inte}
    \operatorname{Cov}(g)=M_S,
\qquad
(M_S\varphi)(z):=S(z)\varphi(z),
\quad \varphi\in X,
\end{equation}
where \(S\in L^\infty(\Omega)\) is the unknown nonnegative source strength function.
Define the near-field operator
\begin{equation}
    \mathcal G_D:L^2(\Omega)\to L^2(\Gamma),
\qquad
(\mathcal G_D\varphi)(x)
:=
\int_\Omega G_D(x,z)\varphi(z)\,dz, \ x\in\Gamma.
\end{equation}
As shown in \cite[Section~2]{hohage2025passive}, the measured field \(u|_\Gamma=\mathcal G_Dg\) is a well-defined \(L^2(\Gamma)\)-valued Gaussian random variable. Its correlation function is given by
\begin{equation}\label{kernel}
    \begin{aligned}
c_{D,S}(x,y)
=\mathbb E\left[u(x)\overline{u(y)}\right]
&=\int_\Omega\int_\Omega
G_D(x,z)\overline{G_D(y,z')}
S(z)\delta(z-z')\,dz'\,dz\\
&=\int_\Omega
G_D(x,z)\overline{G_D(y,z)}S(z)\,dz,
\qquad x,y\in\Gamma.
\end{aligned}
\end{equation}
The corresponding near-field covariance operator \(\mathcal C(D,S):L^2(\Gamma)\to L^2(\Gamma)\) is the integral operator with kernel \(c_{D,S}\):
\begin{equation}\label{op}
    [\mathcal C(D,S)f](x)
=
\int_\Gamma c_{D,S}(x,y)f(y)\,ds(y),
\qquad x\in\Gamma.
\end{equation}
Equivalently,
$\mathcal C(D,S)=\mathcal G_D M_S\mathcal G_D^\ast$
where \(\mathcal G_D^\ast\) denotes the adjoint of \(\mathcal G_D\).

The well-posedness of the scattering problem with generalized Gaussian sources has been established in \cite[Section~2]{hohage2025passive}.  Since \(M_S\) is a bounded nonnegative multiplication operator and \(\mathcal G_D\) is Hilbert--Schmidt, \(\mathcal C(D,S)\) is a nonnegative, self-adjoint, trace-class operator on \(L^2(\Gamma)\).

\subsection{Inverse problem and uniqueness}

The near-field covariance operator defines the forward map \((D,S)\mapsto \mathcal C(D,S)\). The inverse problem considered in this paper is to simultaneously determine the obstacle \(D\) and the source intensity function \(S\) from near-field correlation data on \(\Gamma\).
The uniqueness of the simultaneous recovery of both unknowns follows from the result of \cite{hohage2025passive} stated below.
\begin{theorem}[{\cite[Theorem~ 1.2]{hohage2025passive}}]\label{liumeng}
   Let \(d\in\{2,3\}\) and \(k>0\). For \(j=1,2\), let \(D_j\subset\mathbb R^d\) be bounded sound-soft obstacles with \(C^2\) boundaries and connected exteriors. Let \(g_j\) be centered complex Gaussian generalized random sources supported in a known bounded domain \(\Omega\), with \(\overline\Omega\cap\overline D_j=\varnothing\). Suppose that
\[
\operatorname{Cov}(g_j)=M_{S_j},
\qquad
S_j\in L^\infty(\Omega),
\qquad
S_j>0\quad\text{a.e. in }\Omega.
\]
Let \(\Gamma\) be the boundary of a bounded Lipschitz domain containing \(\overline\Omega\cup\overline D_1\cup\overline D_2\) in its interior. Then
\[
\mathcal C(D_1,S_1)=\mathcal C(D_2,S_2)
\quad\Longrightarrow\quad
D_1=D_2,\qquad
S_1=S_2\quad\text{a.e. in }\Omega.
\]
\end{theorem}

% \autoref{liumeng} establishes the unique identifiability of both the obstacle and the source strength from exact near-field correlation data. In the following section, we develop a joint Bayesian formulation for the simultaneous reconstruction of these two unknowns.

\section{ Bayesian formulation}\label{Bayesian Inversion}

\subsection{Prior models for the obstacle and source intensity}\label{Shape prior construction and regularity}
We first introduce prior models for the obstacle geometry and the source intensity.
Motivated by the SPDE characterization of Mat\'ern Gaussian fields and its extension to Riemannian manifolds \cite{Lindgren2011}, we adopt a 
  Whittle--Mat\'ern type Gaussian prior  for the shape parameter \(q\) on \(\mathcal M\). 
  To accommodate both two- and three-dimensional obstacles, let \(\mathcal M\) be a smooth, compact and connected Riemannian manifold without boundary. We consider the decomposition $q=q_0\phi_0+\widetilde q$,  $\phi_0=|\mathcal M|^{-1/2}$,  with independent Gaussian components
\begin{equation}\label{xianprior}
q_0\sim\mathcal N(m_0,\delta_0^2),
\qquad
\widetilde q\sim\mathcal N(0,\mathcal C_q),
\qquad
\mathcal C_q
=
\tau_q^2(\kappa_q^2I-\Delta_{\mathcal M})^{-p}.
\end{equation}
Here $\Delta_{\mathcal M}$ denotes the Laplace--Beltrami operator restricted to the mean-zero subspace of $L^2(\mathcal M)$. The parameters $\tau_q,\kappa_q>0$ determine the covariance scale and spectral weighting respectively,  while $p>\dim(\mathcal M)/2$ governs the high-frequency decay and ensures that $\mathcal C_q$ is trace-class. Related Whittle--Mat\'ern type covariance operators have also been considered in other Bayesian inverse problems, including  electrical impedance tomography \cite{RoininenHuttunenLasanen2014} and level-set-based inverse elastic scattering \cite{Huang2021}.

% For two-dimensional star-shaped obstacles, the Gaussian shape priors considered in \cite{BuiThanhGhattas2014,YinYan2024} prescribe an \(n^{-3}\) decay for the standard deviation of the \(n\)-th Fourier mode. This corresponds to the covariance operator \((-\Delta_{\mathbb S^1})^{-3}\) on the mean-zero subspace of \(L^2(\mathbb S^1)\) and ensures sufficient boundary regularity. However, the prescribed decay fixes the relative weights of the nonconstant modes and offers limited flexibility in adjusting their spectral contributions. 

% To allow greater flexibility in the spectral weights and accommodate both two- and three-dimensional obstacles, 

Let $\{(\lambda_j,\phi_j)\}_{j\ge1}$ denote the eigenpairs of $-\Delta_{\mathcal M}$ on the mean-zero subspace, with eigenvalues counted according to multiplicity. The standard deviation of the coefficient associated with $\phi_j$ is
\begin{equation}\label{shape_spectral_weights}
    \gamma_j
=
\tau_q(\kappa_q^2+\lambda_j)^{-p/2}
\sim
\begin{cases}
\tau_q\kappa_q^{-p},
&\lambda_j/\kappa_q^2\to0,\\[2pt]
\tau_q\lambda_j^{-p/2},
&\lambda_j/\kappa_q^2\to\infty.
\end{cases}
\end{equation}
% The spectral shift $\kappa_q^2$ in \eqref{xianprior} therefore adjusts the relative weights of the lower modes without changing the asymptotic decay rate.
For star-shaped obstacles in $\mathbb R^d$, the parameter manifold is taken as $\mathcal M=\mathbb S^{d-1}$, with the boundary represented by
\begin{equation}\label{shape_radial_boundary}
\partial D(q)=\left\{e^{q(\hat x)}\hat x:\hat x\in\mathbb S^{d-1}\right\}.
\end{equation}
In two dimensions, the choice $p=3$ gives the Fourier coefficient standard deviations
$\gamma_n=\tau_q(\kappa_q^2+n^2)^{-3/2}$ for $n\ge1$.
For low- and intermediate-frequency modes (\(n\lesssim\kappa_q\)), the spectral weights $\gamma_n$ can be flexibly adjusted through \(\kappa_q\), with \(\gamma_n\approx\tau_q\kappa_q^{-3}\) for \(n\ll\kappa_q\). For high-frequency modes (\(n\gg\kappa_q\)), we have \(\gamma_n\sim\tau_q n^{-3}\), recovering the classical asymptotic decay used in  shape priors in \cite{BuiThanhGhattas2014,YinYan2024}. In three dimensions, the corresponding spherical harmonic coefficients have standard deviations
\begin{equation}\label{shape_3d_spectral_weights}
\gamma_\ell=\tau_q\bigl(\kappa_q^2+\ell(\ell+1)\bigr)^{-p/2},\qquad \ell\ge1.
\end{equation}
Let $\mu_q$ denote the shape Gaussian  prior induced by \eqref{xianprior}. The regularity of $\mu_q$ is established in \autoref{Prior Regularity}.

For the unknown source intensity $S$, we consider the decomposition
\begin{equation}\label{source_decomposition}
    S(z)=S_0+s(z),\qquad z\in\Omega,
\end{equation}
where $S_0>0$ denotes an unknown constant background intensity and $s$ describes the spatial fluctuations. The spatial fluctuations \(s\) are modeled as a centered Gaussian random field with the anisotropic squared-exponential covariance kernel
\begin{equation}\label{source_gp_kernel}
% s\mid\boldsymbol{\vartheta}_S\sim\mathcal{GP}(0,c_{\boldsymbol{\vartheta}_S}),\quad
c_{\boldsymbol{\vartheta}_S}(z,z')
=\sigma_S^2\exp\left[-\frac12\sum_{r=1}^{d}
\frac{(z_r-z_r')^2}{\ell_r^2}\right],\qquad z,z'\in\Omega.
\end{equation}
Here, \(\sigma_S>0\) controls the fluctuation amplitude and \(\ell_r>0\) determines the correlation length along the \(r\)-th coordinate direction. Collect the source hyperparameters as $\boldsymbol{\vartheta}_S=(S_0,\sigma_S,\ell_1,\ldots,\ell_d)^{\mathsf T}$. 
% Note that, for fixed admissible hyperparameters, the squared-exponential kernel \eqref{source_gp_kernel} admits a continuous modification of $s$ on $\overline\Omega$, thereby ensuring that $S\in L^\infty(\Omega)$ almost surely.
The source intensity is then represented by a finite-dimensional expansion
\begin{equation}\label{source_nodal_expansion}
    S_h(z)=S_0+\sum_{j=1}^{N_S}s_j\psi_j(z),
\qquad z\in\Omega,
\end{equation}
where \(\{\psi_j\}_{j=1}^{N_S}\) are nodal basis functions satisfying \(\psi_j(z_i)=\delta_{ij}\) and \(\boldsymbol s=(s_1,\ldots,s_{N_S})^{\mathsf T}\) contains the nodal values of the fluctuations. The Gaussian  prior \eqref{source_gp_kernel} then yields
\begin{equation}\label{15}
    \boldsymbol s\mid\boldsymbol{\vartheta}_S
\sim
\mathcal N\left(0,\Gamma_S(\boldsymbol{\vartheta}_S)\right),
\qquad
(\Gamma_S)_{ij}=c_{\boldsymbol{\vartheta}_S}(z_i,z_j).
\end{equation}

Since the source hyperparameters are generally unknown, a hierarchical Bayesian model is adopted to infer them jointly with the obstacle geometry and source coefficients. Specifically, independent log-uniform hyperpriors are used for the components \(\vartheta_{S,j}\) of \(\boldsymbol\vartheta_S\):
\begin{equation}\label{log}
    \log\vartheta_{S,j}
\sim
\mathcal U\left(
\log\vartheta_{S,j}^{\min},
\log\vartheta_{S,j}^{\max}
\right),
\qquad j=1,\ldots,d+2.
\end{equation}
The log-uniform choice \eqref{log} allows the hyperparameters to vary across different orders of magnitude while giving equal prior weight to equal multiplicative intervals. For  \(S_0\) and \(\sigma_S\), the prior ranges will be  further determined by a reference intensity scale \(S_{\mathrm{ref}}\ge s_*>0\) estimated from the sample correlation data, whereas those for $\ell_r$ are determined by the source region geometry and spatial discretization, as detailed in our later numerical experiments.
Under the assumption of \emph{a priori} independence between the obstacle shape and the source hyperparameters, the joint prior takes the form
\begin{equation}\label{aaa}\mu_0(dq,d\boldsymbol{s},d\boldsymbol{\vartheta}_S)
=
\mu_q(dq)\,
\mathcal N\!\left(
d\boldsymbol{s};0,\Gamma_S(\boldsymbol{\vartheta}_S)
\right)
\pi_{\boldsymbol{\vartheta}}(d\boldsymbol{\vartheta}_S).
\end{equation}
Here $\pi_{\boldsymbol{\vartheta}}$ denotes the hyperprior distribution.

\begin{remark}[Nonnegativity of the source intensity]\label{rem:source_positivity}
Although the physical source intensity is required to be nonnegative, the map \(S\mapsto\mathcal G_D M_S\mathcal G_D^\ast\) can be extended linearly to bounded real-valued functions. Following \cite{aarset2026optimal}, here we consider this extended  source intensity  for our joint Bayesian inverse problem. Negative values of $S$ lack a physical covariance interpretation, but the extended forward map and Gaussian likelihood remain well-defined, allowing posterior inference and uncertainty quantification. The numerical experiments further show that nonnegative projection of the posterior source samples produces only small relative changes in the sampled source fields.
 \end{remark}

\subsection{Prior Regularity }\label{Prior Regularity}
This subsection examines the regularity of the priors introduced in \autoref{Shape prior construction and regularity}. For the shape prior, the Whittle--Mat\'ern type construction  \eqref{xianprior} yields the following  regularity result:
\begin{theorem}\label{dingli1}
  Let \(\mathcal M\) be a smooth, compact, connected \(m\)-dimensional Riemannian manifold without boundary. Suppose that \(\tau_q,\kappa_q>0\) and \(p>m/2\). Then the  prior \eqref{xianprior} defines a Gaussian probability measure \(\mu_q\) on \(L^2(\mathcal M)\), satisfying
\[
\mu_q\bigl(H^s(\mathcal M)\bigr)=1,
\qquad
0\le s<p-\frac m2.
\]
\end{theorem}
\begin{proof}
        Let \(\{(\lambda_j,\phi_j)\}_{j\ge0}\) be the eigenpairs of \(-\Delta_{\mathcal M}\), ordered with multiplicity, where  \(\{\phi_j\}_{j\ge0}\) forms an orthonormal basis of \(L^2(\mathcal M)\), $0=\lambda_0<\lambda_1\le\lambda_2\le\cdots$,
$\phi_0=|\mathcal M|^{-1/2}$. By Weyls law, since \(p>m/2\), we have
\[
\operatorname{Tr}(\mathcal C_q)
=\sum_{j\ge1}\gamma_j^2
=\tau_q^2\sum_{j\ge1}(\kappa_q^2+\lambda_j)^{-p}
<\infty.
\]
Thus \(\mathcal C_q: \mathcal C_q\phi_j
=
\tau_q^2(\kappa_q^2+\lambda_j)^{-p}\phi_j\) is a positive, self-adjoint and trace-class operator on the mean-zero subspace \(L_0^2(\mathcal M)\). 
By  \cite[Proposition ~ 2.7]{LangPereira2023}, \(\widetilde q\) in \eqref{xianprior} is therefore well-defined as an \(L_0^2(\mathcal M)\)-valued Gaussian random variable. Together with the independent Gaussian constant mode \(q_0\phi_0\), we know that
\begin{equation}\label{haha}
q=q_0\phi_0+\widetilde q
=q_0\phi_0+\sum_{j\ge1}\gamma_j\xi_j\phi_j,
\qquad
\xi_j\overset{\mathrm{i.i.d.}}{\sim}\mathcal N(0,1),
\end{equation}
where \(\{\xi_j\}_{j\geq1}\) are independent of \(q_0\). Hence the series  \eqref{haha} converges in \(L^2(\mathbb P;L^2(\mathcal M))\), thereby inducing a Gaussian probability measure \(\mu_q\) on \(L^2(\mathcal M)\).

For \(0\le s<p-m/2\), the spectral Sobolev norm and Weyl's law give
\[
\mathbb E\|q\|_{H^s(\mathcal M)}^2
=m_0^2+\delta_0^2
+\sum_{j\ge1}(1+\lambda_j)^s\gamma_j^2\le m_0^2+\delta_0^2
+C_s\tau_q^2\sum_{j\ge1}j^{2(s-p)/m}
<\infty.
\]
Therefore, \(q\in H^s(\mathcal M)\) almost surely and hence
$\mu_q\bigl(H^s(\mathcal M)\bigr)=1$ for 
$ 0\leq s<p-\frac m2$.
This completes the proof.
\end{proof}

For two-dimensional star-shaped obstacles, taking \(\mathcal M=\mathbb S^1\) and \(p=3\) gives the following stronger regularity result:
\begin{Corollary}
Let \(\mu_q\) be the prior defined in \eqref{xianprior} with \(\mathcal M=\mathbb S^1\) and \(p=3\). Then
\[
\mu_q\bigl(C_{\mathrm{per}}^{2,\beta}([0,2\pi])\bigr)=1,
\qquad 0<\beta<\frac12.
\]
\end{Corollary}
\begin{proof}
     By \autoref{dingli1}, \(q\in H^2(\mathbb S^1)\) almost surely. The second weak derivative of \(q\) can be expressed as
     \begin{equation}\label{ah}
q''(\theta)
=
-\frac{\tau_q}{\sqrt{\pi}}
\sum_{n\ge1}
n^2(\kappa_q^2+n^2)^{-3/2}
\bigl(a_n\cos(n\theta)+b_n\sin(n\theta)\bigr),
\end{equation}
where \(a_n,b_n\) are independent standard Gaussian random variables and $\frac 1 {\sqrt{\pi}} \cos(n\theta)$, $\frac 1 {\sqrt{\pi}}\sin(n\theta)$ are orthonormal eigenfunctions of \(-\Delta_{\mathbb S^1}\). Since
$n^4(\kappa_q^2+n^2)^{-3}\le n^{-2}$,   \eqref{ah} converges in mean square for each \(\theta\). For \(h=|\theta-\theta'|\le1\), independence of the coefficients yields
\[
\begin{aligned}
\mathbb E|q''(\theta)-q''(\theta')|^2
&=\frac{2\tau_q^2}{\pi}
\sum_{n\ge1}
n^4(\kappa_q^2+n^2)^{-3}
\bigl(1-\cos(n(\theta-\theta'))\bigr)\\
&\le C\sum_{n\ge1}n^{-2}\min\{1,n^2h^2\}\le Ch.
\end{aligned}
\]
Since \(q''(\theta)-q''(\theta')\) is a centered Gaussian random variable, for every \(r>2\), we have 
\begin{equation}\label{es}
    \mathbb E|q''(\theta)-q''(\theta')|^r
\le C_r h^{r/2}.
\end{equation} 
For any \(0<\beta<1/2\), there exists \(r>2\) such that \(\beta<1/2-1/r\). By \eqref{es} and the Kolmogorov continuity theorem, \(q''\) admits  a $\beta-$H\"{o}lder continuous modification. Together with \(q\in H^2(\mathbb S^1)\) almost surely,
this proves the claimed regularity.
\end{proof}
For the source intensity  prior \eqref{source_decomposition}\eqref{source_gp_kernel}, we have the following regularity result:
\begin{Proposition}
    Let \(\Omega\subset\mathbb R^d\) be a bounded domain, \(d=2,3\). Under the hyperpriors in  \eqref{log}, the source intensity \(S\) satisfies
\[
\mathbb P\big(S\in C(\overline{\Omega})\big)=1.
\]
In particular, \(S\in L^\infty(\Omega)\) almost surely.
\end{Proposition}
\begin{proof}
  Fix the hyperparameters \(\boldsymbol{\vartheta}_S\). For any \(z,z'\in\overline{\Omega}\), the squared-exponential covariance kernel \eqref{source_gp_kernel} gives
\[
\mathbb E\bigl[|s(z)-s(z')|^2
\mid\boldsymbol{\vartheta}_S\bigr]
=2\sigma_S^2\left(
1-\exp\left[
-\frac12\sum_{j=1}^{d}
\frac{(z_j-z_j')^2}{\ell_j^2}
\right]\right)\le C_{\boldsymbol{\vartheta}_S}|z-z'|^2.
\]
The Gaussian moment estimates then yield,  for every \(r\ge2\),
$\mathbb E\bigl[|s(z)-s(z')|^r
\mid\boldsymbol{\vartheta}_S\bigr]
\le C_{r,\boldsymbol{\vartheta}_S}|z-z'|^r.$
For any \(r>d\),  the Kolmogorov continuity theorem implies that \(s\) admits a continuous modification on \(\overline{\Omega}\). Since \(S_0\) is spatially constant, we have \(\mathbb P(S\in C(\overline{\Omega})\mid\boldsymbol\vartheta_S)=1\) for every admissible \(\boldsymbol\vartheta_S\). Integrating over the hyperprior yields \(\mathbb P(S\in C(\overline{\Omega}))=1\). Since \(\overline{\Omega}\) is compact, it follows that \(S\in L^\infty(\Omega)\) almost surely.
\end{proof}

\subsection{Observation model and likelihood}\label{Likelihood and posterior distribution}Let \(\mathcal A\) denote the set of admissible shape parameters for which the source region \(\Omega\) and receiver locations \(\{x_j\}_{j=1}^J\) lie outside the obstacle and remain separated from its boundary by a uniform positive distance. The Bayesian inference is restricted to geometrically admissible obstacle configurations. Let \(x_1,\ldots,x_J\in\Gamma\) denote the receiver locations. For a given obstacle \(D(q)\) and source intensity \(S\), the correlation kernel \(c_{D,S}(x,y)=\mathbb E[u(x)\overline{u(y)}]\)  in \(\eqref{kernel}\) induces the receiver correlation matrix
\begin{equation}\label{C}
    \mathbf C(q,S)
:=
\bigl(c_{D(q),S}(x_i,x_j)\bigr)_{i,j=1}^{J}.
\end{equation} 
% Since \(\mathbf C(q,S)\) involves an expectation over the random source,  
In practice, only finitely many noisy realizations of the receiver field are available. We therefore use sample correlations and account for their statistical error in the likelihood.
Specifically, consider \(M\) independent realizations of the measured field
\[
\mathbf U_m^\delta
=
\mathbf U_m+\sigma_\delta\boldsymbol\varepsilon_m,
\qquad m=1,\ldots,M,
\]
where
$\mathbf U_m
=
\bigl(u_m(x_1),\ldots,u_m(x_J)\bigr)^{\mathsf T}$
denotes the field vector generated by the \(m\)-th source realization. The receiver noise is assumed to be independent of the source fields and satisfies
$\boldsymbol\varepsilon_m
\overset{\mathrm{i.i.d.}}{\sim}
\mathcal{CN}(0,I_J),$
here \(\sigma_\delta>0\) denotes the known standard deviation of the receiver noise.
Consequently,
\begin{equation}
    \mathbb E\left[
\mathbf U_m^\delta(\mathbf U_m^\delta)^\ast
\right]
=
\mathbf C(q^\dagger,S^\dagger)+\sigma_\delta^2I_J,
\end{equation}
where \((q^\dagger,S^\dagger)\) denotes the true obstacle and source intensity. Subtracting the known noise covariance from the empirical correlation yields the estimator
\begin{equation}\label{cobs}
    \mathbf C_M^{\mathrm{obs}}
:=
\frac1M\sum_{m=1}^{M}
\mathbf U_m^\delta(\mathbf U_m^\delta)^\ast
-\sigma_\delta^2I_J.
\end{equation}
It follows that
$\mathbb E[\mathbf C_M^{\mathrm{obs}}]
=
\mathbf C(q^\dagger,S^\dagger)$
so that \(\mathbf C_M^{\mathrm{obs}}\) is an unbiased estimator of the receiver correlation matrix.

To represent the correlation data and their errors in real coordinates without redundancy, we introduce the norm-preserving vectorization \(\operatorname{hvec}\): for a Hermitian matrix \(H\in\mathbb C^{J\times J}\), define
\[
\operatorname{hvec}(H)
:=
\left(
H_{11},\ldots,H_{JJ},
\left\{
\sqrt{2}\operatorname{Re}H_{ij},
\sqrt{2}\operatorname{Im}H_{ij}
\right\}_{i<j}
\right)^\top
\in\mathbb R^{J^2}.
\]
The operation $\operatorname{hvec}$ preserves the Frobenius norm, i.e., $\|\operatorname{hvec}(\mathbf C_M^{\mathrm{obs}})\|_2
=
\|\mathbf C_M^{\mathrm{obs}}\|_{\mathrm F}.$
The observed data and the corresponding discrete correlation forward map are then defined by
\begin{equation}\label{HH}
  \boldsymbol y^{\mathrm{obs}}
:=
\operatorname{hvec}(\mathbf C_M^{\mathrm{obs}}),
\qquad \mathcal H(q,S)
:=
\operatorname{hvec}(\mathbf C(q,S)).
\end{equation}
To characterize the statistical error in the empirical correlations, let
$Z_m:=\operatorname{hvec}(\mathbf U_m^\delta(\mathbf U_m^\delta)^\ast-\sigma_\delta^2I_J)
$ for $m=1,\ldots,M$, 
here \(Z_m\in\mathbb R^{J^2}\) represents the noise-corrected correlation contribution from the \(m\)-th measurement in real coordinates.
By the definition of \(\mathbf C_M^{\mathrm{obs}}\) and the linearity of \(\operatorname{hvec}\), the observed data can be expressed as
$\boldsymbol y^{\mathrm{obs}}
=\operatorname{hvec}(\mathbf C_M^{\mathrm{obs}})=\frac1M\sum_{m=1}^{M}Z_m.$
Since \(Z_1,\ldots,Z_M\) are independent and identically distributed,
\begin{equation}\label{wupian}
\begin{aligned}
\mathbb E[\boldsymbol y^{\mathrm{obs}}]
&=\operatorname{hvec}\!\left(\mathbb E[\mathbf C_M^{\mathrm{obs}}]\right)
=\operatorname{hvec}\!\left(\mathbf C(q^\dagger,S^\dagger)\right)
=\mathcal H(q^\dagger,S^\dagger),\\
\operatorname{Cov}(\boldsymbol y^{\mathrm{obs}})
&=\frac1M\operatorname{Cov}(Z_1).
\end{aligned}
\end{equation}
The covariance of the empirical correlation error can therefore be estimated directly from the measured realizations. We use the empirical estimate
\begin{equation}\label{raw}
\Gamma_{\mathrm{raw}}
=\frac{1}{M(M-1)}\sum_{m=1}^{M}
(Z_m-\boldsymbol y^{\mathrm{obs}})
(Z_m-\boldsymbol y^{\mathrm{obs}})^{\mathsf T}.
\end{equation}
To ensure positive definiteness, a small diagonal regularization is introduced:
\begin{equation}\label{Gamma}
    \Gamma_\eta
=
\Gamma_{\mathrm{raw}}+\epsilon I_{J^2},\qquad \text{for some small} \ \epsilon>0.
\end{equation}
For sufficiently large \(M\), the central limit theorem motivates a Gaussian approximation to the statistical fluctuations of the empirical correlation data. Accordingly, we adopt the observation model
\begin{equation}\label{bayesian}
    \boldsymbol y^{\mathrm{obs}}
=
\mathcal H(q,S_h)+\boldsymbol\eta,\qquad \boldsymbol\eta\sim\mathcal N(0,\Gamma_\eta),
\end{equation}
where \(S_h\) is the finite-dimensional source intensity introduced in \eqref{source_nodal_expansion}. The data-driven covariance matrix \(\Gamma_\eta\) accounts for the variances and correlations of the empirical correlation errors and is treated as fixed during posterior inference.

The corresponding Gaussian likelihood is characterized by the potential
\begin{equation}\label{like}
\begin{aligned}
\Phi(q,\boldsymbol s,\boldsymbol{\vartheta}_S;\boldsymbol y^{\mathrm{obs}})
&=\frac12
\|\boldsymbol y^{\mathrm{obs}}-\mathcal H(q,S_h)\|_{\Gamma_\eta}^2\\
&=\frac12
\bigl(\boldsymbol y^{\mathrm{obs}}-\mathcal H(q,S_h)\bigr)^{\mathsf T}
\Gamma_\eta^{-1}
\bigl(\boldsymbol y^{\mathrm{obs}}-\mathcal H(q,S_h)\bigr)\\
&=\frac12
\|\mathbf C_M^{\mathrm{obs}}-\mathbf C(q,S_h)\|_{\mathcal W}^2.
\end{aligned}
\end{equation}
where the weighted norm is defined by
$\|H\|_{\mathcal W}^{2}
:=
\operatorname{hvec}(H)^{\mathsf T}
\Gamma_\eta^{-1}\operatorname{hvec}(H)$
for any Hermitian matrix \(H\in\mathbb C^{J\times J}\).
Together with the joint prior introduced in \autoref{Shape prior construction and regularity}, the likelihood \eqref{like} provides the Bayesian formulation for the simultaneous recovery of the obstacle geometry and source intensity.

\section{Posterior inference and sampling}\label{Posterior inference and sampling}
\subsection{Gaussian marginalization and posterior formulation}\label{Gaussian marginalization and posterior formulation}
In the inverse problem considered here, changes in obstacle geometry may be partially compensated  by variations in the source intensity, leading to  similar correlation measurements. Such interplay can induce strong posterior dependence between the two unknowns and thus complicate their simultaneous inference.

To address this difficulty, we exploit the linear dependence of the correlation map on the source intensity and the Gaussian structure of the source prior to marginalize the source coefficients analytically.
By the linearity of the correlation forward map and the expansion  \eqref{source_nodal_expansion}, we obtain
\begin{equation}\label{28}
\mathcal H(q,S_h)
=
S_0\boldsymbol c_{\mathrm{unit}}(q)
+
A(q)\boldsymbol s,
\end{equation}
where
$\boldsymbol c_{\mathrm{unit}}(q)
=\mathcal H(q,1)$ and 
$A(q)
=
\bigl[
\mathcal H(q,\psi_1),\ldots,
\mathcal H(q,\psi_{N_S})
\bigr]
\in\mathbb R^{J^2\times N_S}$.
Combining \eqref{28} with the observation model \eqref{bayesian} leads to
\begin{equation}\label{dad1}
\begin{aligned}
\boldsymbol y^{\mathrm{obs}}
=
S_0\boldsymbol c_{\mathrm{unit}}(q)
+A(q)\boldsymbol s+\boldsymbol\eta,
\end{aligned}
\end{equation}
where \(\boldsymbol s\mid\boldsymbol\vartheta_S\sim\mathcal N(0,\Gamma_S(\boldsymbol\vartheta_S))\) and \(\boldsymbol\eta\sim\mathcal N(0,\Gamma_\eta)\) are independent.
The resulting linear-Gaussian structure allows the source coefficients \(\boldsymbol s\) to be marginalized analytically.
 For fixed \(q\) and \(\boldsymbol{\vartheta}_S\), integrating the  likelihood with respect to the Gaussian prior of \(\boldsymbol s\) yields
\begin{equation}\label{30}
    p(\boldsymbol y^{\mathrm{obs}}\mid q,\boldsymbol{\vartheta}_S)
=
\int_{\mathbb R^{N_S}}
p(\boldsymbol y^{\mathrm{obs}}\mid q,\boldsymbol s,\boldsymbol{\vartheta}_S)
\,\mathcal N(d\boldsymbol s;0,\Gamma_S).
\end{equation}
Since \(A(q)\boldsymbol s\) and \(\boldsymbol\eta\) are independent Gaussian random vectors, the marginal likelihood remains Gaussian:
\begin{equation}
\boldsymbol y^{\mathrm{obs}}
\mid q,\boldsymbol{\vartheta}_S
\sim
\mathcal N\left(
S_0\boldsymbol c_{\mathrm{unit}}(q),
\Sigma(q,\boldsymbol{\vartheta}_S)
\right),\ 
\end{equation}
where $\Sigma(q,\boldsymbol\vartheta_S)
=
\Gamma_\eta+
A(q)\Gamma_S(\boldsymbol\vartheta_S)A(q)^{\mathsf T}.$
Here \(A(q)\Gamma_S  A(q)^{\mathsf T}\)  represents the contribution of source uncertainty to the covariance of the marginal likelihood.

Define the residual
$\boldsymbol r(q,\boldsymbol{\vartheta}_S)
=
\boldsymbol y^{\mathrm{obs}}
-
S_0\boldsymbol c_{\mathrm{unit}}(q)$.
The corresponding marginal likelihood potential is
\begin{equation}\label{32}
\Phi_{\mathrm{marg}}
(q,\boldsymbol{\vartheta}_S;\boldsymbol y^{\mathrm{obs}})
={}
\frac12
\boldsymbol r^{\mathsf T}
\Sigma(q,\boldsymbol{\vartheta}_S)^{-1}
\boldsymbol r+
\frac12
\log\det\Sigma(q,\boldsymbol{\vartheta}_S),
\end{equation}
up to an additive constant independent of \(q\) and \(\boldsymbol\vartheta_S\). By Bayes' formula, the marginal posterior distribution $\mu^{\boldsymbol y^{\mathrm{obs}}}$ of \((q,\boldsymbol{\vartheta}_S)\) is characterized by
\begin{equation}\label{34}
\frac{d\mu^{\boldsymbol y^{\mathrm{obs}}}}
{d(\mu_q\otimes\pi_{\boldsymbol{\vartheta}})}
(q,\boldsymbol{\vartheta}_S)
=
\frac{1}{Z(\boldsymbol y^{\mathrm{obs}})}
\boldsymbol{1}_{\mathcal A}(q)\exp\left[
-\Phi_{\mathrm{marg}}
(q,\boldsymbol{\vartheta}_S;
\boldsymbol y^{\mathrm{obs}})
\right],
\end{equation}
where
\[
Z(\boldsymbol y^{\mathrm{obs}})
=
\int_{\mathcal A}\int
\exp\left[
-\Phi_{\mathrm{marg}}
(q,\boldsymbol{\vartheta}_S;
\boldsymbol y^{\mathrm{obs}})
\right]
\mu_q(dq)\,
\pi_{\boldsymbol{\vartheta}}(d\boldsymbol{\vartheta}_S)
\]
is the normalizing constant.

For fixed \(q\) and \(\boldsymbol\vartheta_S\), the source coefficients can still be recovered from a Gaussian posterior with explicit mean and covariance:
\begin{equation}\label{condi}
    \boldsymbol s\mid
\boldsymbol y^{\mathrm{obs}},q,\boldsymbol{\vartheta}_S
\sim\mathcal N(\boldsymbol m_s,C_s),
\end{equation}
where
\[
\boldsymbol m_s
=\Gamma_S A(q)^{\mathsf T}
\Sigma(q,\boldsymbol{\vartheta}_S)^{-1}\boldsymbol r,\qquad
C_s
=\Gamma_S-\Gamma_S A(q)^{\mathsf T}
\Sigma(q,\boldsymbol{\vartheta}_S)^{-1}A(q)\Gamma_S.
\]
The marginal posterior  \(\mu^{\boldsymbol y^{\mathrm{obs}}}\) in \eqref{34} and the conditional Gaussian posterior \eqref{condi} together determine the full joint posterior through the factorization
\begin{equation}\label{fenjie1}
\mu_{\mathrm{full}}^{\boldsymbol y^{\mathrm{obs}}}
(dq,d\boldsymbol{\vartheta}_S,d\boldsymbol s)=
\mathcal N(d\boldsymbol s;\boldsymbol m_s,C_s)\,
\mu^{\boldsymbol y^{\mathrm{obs}}}
(dq,d\boldsymbol{\vartheta}_S).
\end{equation}
The factorization  \eqref{fenjie1} enables sampling over the reduced parameter space of the obstacle geometry and source hyperparameters, while the source coefficients can be subsequently recovered from their conditional Gaussian posterior. Thus, the dimensionality of the posterior inference problem can be reduced without neglecting the uncertainty associated with the source intensity.

\subsection{Hessian-informed MCMC method}\label{Hessian-informed MCMC method}

After source marginalization, the nonlinear dependence on obstacle geometry can still make the posterior difficult to sample. Standard pCN--MCMC proposals \cite{CotterRobertsStuartWhite2013}  are based on the shape prior and may lead to slow mixing when the
posterior differs substantially from that prior. Motivated by \cite{Hu2017,Cui2016,Pinski2015,Petra2014,RudolfSprungk2018}, we develop a Hessian-informed MCMC method in which shape proposals are guided by local posterior geometry. The key idea is to construct a Gaussian reference distribution through preliminary posterior exploration and local quadratic approximation, allowing the subsequent proposals to better adapt to the posterior structure.

 To construct such proposals, let \(\{\phi_j\}_{j\geq 0}\) denote the orthonormal eigenfunctions of the Laplace--Beltrami operator on \(\mathcal M=\mathbb S^{d-1}\), \(d=2,3\). The shape parameter is represented through a truncated expansion
$q_N(\widehat x)=\sum_{j=0}^{d_q-1}a_j\phi_j(\widehat x)$ for $\widehat x\in\mathcal M$.
Let \(\boldsymbol a=(a_0,\ldots,a_{d_q-1})^{\mathsf T}\in\mathbb R^{d_q}\) denote the corresponding shape coefficient vector. Under the Gaussian shape prior 
\eqref{xianprior}, the coefficients   satisfy
$\boldsymbol a\sim\mathcal N(\boldsymbol m_q,\Gamma_q)$
where 
\[\boldsymbol m_q=(m_0,0,\ldots,0)^{\mathsf T}, \qquad \Gamma_q=\operatorname{diag}(\delta_0^2,\gamma_1^2,\ldots,\gamma_{d_q-1}^2),\qquad \gamma_j^2=\tau_q^2(\kappa_q^2+\lambda_j)^{-p}.\]
Here \(\lambda_j\) denotes the eigenvalue of \(-\Delta_{\mathcal M}\) associated with \(\phi_j\), counted according to multiplicity.
Define the prior-standardized coefficients \(\boldsymbol\xi=\Gamma_q^{-1/2}(\boldsymbol a-\boldsymbol m_q)\), then \(\boldsymbol\xi\sim\mathcal N(0,I_{d_q})\). Combining the Gaussian shape prior with the marginal likelihood potential \eqref{32}, the negative log posterior with respect to Lebesgue measure in \(\boldsymbol\xi\) and the hyperprior measure \(\pi_\vartheta\) in \(\boldsymbol\vartheta_S\) is given, up to an additive constant, by
% \begin{equation}
% \mathcal J(\boldsymbol\xi,\boldsymbol{\vartheta}_S)
% =
% \Phi_{\mathrm{marg}}
% \bigl(q(\boldsymbol\xi),\boldsymbol{\vartheta}_S;
% \boldsymbol y^{\mathrm{obs}}\bigr)
% +\frac12\|\boldsymbol\xi\|^2.
% \end{equation}
\begin{equation}
J(\xi,\vartheta_S)=
\begin{cases}
\displaystyle
\Phi_{\mathrm{marg}}\bigl(q(\xi),\vartheta_S;y^{\mathrm{obs}}\bigr)
+\frac12\|\xi\|^2,
& q(\xi)\in\mathcal A,\\[6pt]
+\infty,
& q(\xi)\notin\mathcal A.
\end{cases}
\end{equation}
 The construction of the Gaussian reference distribution begins with a
pilot MCMC run that uses pCN for the shape and random-walk Metropolis for
the source hyperparameters. We select the pilot sample with the smallest
value of \(J\) by setting
$k_\ast=\arg\min_{1\le k\le K_{\mathrm{pilot}}}
J(\boldsymbol{\xi}^{(k)},\boldsymbol{\vartheta}_S^{(k)})$ and 
$(\boldsymbol{\xi}_\ast,\boldsymbol{\vartheta}_S^{\mathrm{ref}})
=(\boldsymbol{\xi}^{(k_\ast)},\boldsymbol{\vartheta}_S^{(k_\ast)}).$
With \(\boldsymbol{\vartheta}_S^{\mathrm{ref}}\) fixed, we locally minimize
\(J(\boldsymbol{\xi},\boldsymbol{\vartheta}_S^{\mathrm{ref}})\) starting from
\(\boldsymbol{\xi}_\ast\) to obtain the reference center
\(\boldsymbol{\xi}_{\mathrm{ref}}\).

Once \((\boldsymbol\xi_{\mathrm{ref}},\boldsymbol\vartheta_S^{\mathrm{ref}})\) is obtained, a second-order Taylor expansion around \((\boldsymbol\xi_{\mathrm{ref}},\boldsymbol\vartheta_S^{\mathrm{ref}})\) is given by
\begin{equation}\label{quap}
    J(\xi,\vartheta_S^{\mathrm{ref}})
\approx {}
J(\xi_{\mathrm{ref}},\vartheta_S^{\mathrm{ref}})+\frac12(\xi-\xi_{\mathrm{ref}})^\top
H_{\mathrm{ref}}
(\xi-\xi_{\mathrm{ref}}),
\end{equation}
where the Hessian of \(J\) is:
\begin{equation}\label{eq:hessian_ref}
    H_{\mathrm{ref}}
=
\nabla_{\boldsymbol\xi}^{2}
\mathcal J\left(
\boldsymbol\xi_{\mathrm{ref}},
\boldsymbol{\vartheta}_S^{\mathrm{ref}}
\right)=
\nabla_{\boldsymbol\xi}^{2}
\Phi_{\mathrm{marg}}\left(
q(\boldsymbol\xi_{\mathrm{ref}}),
\boldsymbol{\vartheta}_S^{\mathrm{ref}};
\boldsymbol y^{\mathrm{obs}}
\right)
+I_{d_q}.
\end{equation}
Since the posterior density is proportional to \(\exp(-J)\), the quadratic approximation \eqref{quap} motivates the Gaussian reference distribution 
$\nu_{\mathrm{ref}}
=
\mathcal N\left(
\boldsymbol\xi_{\mathrm{ref}},
H_{\mathrm{ref}}^{-1}
\right).$
Based on the Gaussian reference measure $\nu_{\mathrm{ref}}$,
a new candidate for the shape update is proposed according to
\begin{equation}\label{proposal}
    \boldsymbol\xi'
=
\boldsymbol\xi_{\mathrm{ref}}
+
\sqrt{1-\beta^2}
(\boldsymbol\xi-\boldsymbol\xi_{\mathrm{ref}})
+
\beta H_{\mathrm{ref}}^{-1/2}\boldsymbol\zeta,
\qquad
\boldsymbol\zeta\sim\mathcal N(0,I_{d_q}).
\end{equation}
Here $\beta\in(0,1)$ controls the proposal step size. It is straightforward to verify that the proposal \eqref{proposal} is reversible with respect to \(\nu_{\mathrm{ref}}\).
To preserve the original marginal posterior as the target distribution, a Metropolis--Hastings correction is applied, yielding the acceptance probability
\begin{equation}\label{shp2}
    \alpha_q(\boldsymbol\xi,\boldsymbol\xi')
=
\min\left\{
1,\,
\exp\left[
J(\boldsymbol\xi,\boldsymbol\vartheta_S)
-J(\boldsymbol\xi',\boldsymbol\vartheta_S)
+Q(\boldsymbol\xi')
-Q(\boldsymbol\xi)
\right]
\right\},
\end{equation}
where
$Q(\boldsymbol\xi)
=
\frac12
(\boldsymbol\xi-\boldsymbol\xi_{\mathrm{ref}})^{\mathsf T}
H_{\mathrm{ref}}
(\boldsymbol\xi-\boldsymbol\xi_{\mathrm{ref}}).$ The additional term \(Q(\boldsymbol\xi')-Q(\boldsymbol\xi)\) accounts for the difference between the Gaussian reference measure \(\nu_{\mathrm{ref}}\) and the target conditional shape posterior \(\pi(\boldsymbol\xi\mid\boldsymbol\vartheta_S,\boldsymbol y^{\mathrm{obs}})\), ensuring that the resulting shape update preserves the marginal posterior \(\mu^{\boldsymbol y^{\mathrm{obs}}}\) of \((q,\boldsymbol\vartheta_S)\).

\subsection{Posterior sampling of source parameters}\label{Posterior sampling of source parameters}
Following each shape update \eqref{proposal}\eqref{shp2}, we fix the shape coefficients \(\boldsymbol\xi\) and proceed to update the source hyperparameters \(\boldsymbol\vartheta_S\). The bounded log-uniform hyperpriors \eqref{log} allow all intensity hyperparameters to be represented on a common scale through the normalized logarithmic coordinates
\[
u_j=
\frac{\log\vartheta_{S,j}-\log\vartheta_{S,j}^{\min}}
{\log\vartheta_{S,j}^{\max}-\log\vartheta_{S,j}^{\min}}
\in[0,1],
\qquad j=1,\ldots,d+2.
\]
Each coordinate \(u_j\) is then updated in turn using a Gaussian random-walk proposal:
$\widetilde u_j=u_j+h_j\zeta_j
$ for $
\zeta_j\sim\mathcal N(0,1)$
where \(h_j>0\) denotes the proposal step size. Proposals outside \([0,1]\) are reflected at the endpoints to preserve the parameter bounds. The corresponding Metropolis--Hastings acceptance probability is given by
\begin{equation}\label{shu}
    \alpha_{\vartheta}
=
\min\left\{
1,\exp\left[
\Phi_{\mathrm{marg}}
\left(q(\boldsymbol\xi),\boldsymbol{\vartheta}_S;
\boldsymbol y^{\mathrm{obs}}\right)
-
\Phi_{\mathrm{marg}}
\left(q(\boldsymbol\xi),\boldsymbol{\vartheta}_S';
\boldsymbol y^{\mathrm{obs}}\right)
\right]
\right\}.
\end{equation}
The shape and source-hyperparameter updates are alternated throughout the MCMC simulation. The proposal step sizes are adjusted during burn-in and fixed thereafter, whereas the Gaussian reference distribution \(\nu_{\mathrm{ref}}\) constructed from the pilot run remains fixed during the main sampling stage.

Finally, for each posterior sample \((q^{(k)},\boldsymbol\vartheta_S^{(k)})\), the source coefficients can be drawn directly from the Gaussian posterior \eqref{condi},
$s^{(k)}
\sim
\mathcal N
\left(
m_s^{(k)},
C_s^{(k)}
\right).$
 By \eqref{fenjie1}, together with the  shape and hyperparameter samples, these  draws provide samples from the full posterior distribution $\mu_{\mathrm{full}}^{\boldsymbol y^{\mathrm{obs}}}
(dq,d\boldsymbol{\vartheta}_S,d\boldsymbol s)$,  allowing posterior inference for both the obstacle geometry and the source intensity. The complete Hessian-informed MCMC procedure is summarized in Algorithm \autoref{alg:hessian_mcmc}.

\begin{algorithm}[t]
\caption{Hessian-informed MCMC method}
\label{alg:hessian_mcmc}
\small
\begin{algorithmic}[1]
\Require Observations $\boldsymbol y^{\mathrm{obs}}$,
initial states, iteration numbers
$K_{\mathrm{pilot}},K,K_{\mathrm{burn}}$
and step sizes
$\beta_{\mathrm{pilot}},\beta,\{h_j\}_{j=1}^{d+2}$.

\Statex \rule{0pt}{1.4\baselineskip} \textbf{Pilot MCMC and Gaussian reference construction}

\State Initialize
$(\boldsymbol\xi_{\mathrm p}^{(0)},
\boldsymbol\vartheta_{S,\mathrm p}^{(0)})$.

\For{$k=0,\ldots,K_{\mathrm{pilot}}-1$}

    \State Propose
    $\widetilde{\boldsymbol\xi}
    =\sqrt{1-\beta_{\mathrm{pilot}}^2}\,
    \boldsymbol\xi_{\mathrm p}^{(k)}
    +\beta_{\mathrm{pilot}}\boldsymbol\zeta$,
    $\boldsymbol\zeta\sim\mathcal N(0,I_{d_q})$.

    \State Set
    $\Phi_k(\boldsymbol\xi)
    =\Phi_{\mathrm{marg}}
    (q(\boldsymbol\xi),
    \boldsymbol\vartheta_{S,\mathrm p}^{(k)};
    \boldsymbol y^{\mathrm{obs}})$.

    \State Set \(\alpha_p=0\) if \(q(\widetilde\xi)\notin\mathcal A\); otherwise, calculate
    $\alpha_{\mathrm p}
    =\min\{1,
    \exp[\Phi_k(\boldsymbol\xi_{\mathrm p}^{(k)})
    -\Phi_k(\widetilde{\boldsymbol\xi})]\}$.

    \State Draw $v\sim\mathcal U(0,1)$;
    set $\boldsymbol\xi_{\mathrm p}^{(k+1)}
    =\widetilde{\boldsymbol\xi}$ if $v<\alpha_{\mathrm p}$,
    else $\boldsymbol\xi_{\mathrm p}^{(k+1)}
    =\boldsymbol\xi_{\mathrm p}^{(k)}$.

    \State Update
    $\boldsymbol\vartheta_{S,\mathrm p}^{(k+1)}$
    using reflected Gaussian random walks
    and acceptance rule \eqref{shu}.

\EndFor

\State Select
$k_*=\operatorname*{arg\,min}_{1\le k\le K_{\mathrm{pilot}}}
J(\boldsymbol\xi_{\mathrm p}^{(k)},
\boldsymbol\vartheta_{S,\mathrm p}^{(k)})$.

\State Set
$(\boldsymbol\xi_*,
\boldsymbol\vartheta_S^{\mathrm{ref}})
=(\boldsymbol\xi_{\mathrm p}^{(k_*)},
\boldsymbol\vartheta_{S,\mathrm p}^{(k_*)})$.

\State Minimize \(J(\xi,\vartheta_S^{\mathrm{ref}})\) locally over admissible shapes, starting from \(\xi^*\), to obtain \(\xi^{\mathrm{ref}}\).

\State Compute $H_{\mathrm{ref}}$
by \eqref{eq:hessian_ref}; set
$\nu_{\mathrm{ref}}
=\mathcal N(\boldsymbol\xi_{\mathrm{ref}},
H_{\mathrm{ref}}^{-1})$.

\Statex \rule{0pt}{1.4\baselineskip}
\textbf{Hessian-informed MCMC}

\State Initialize
$(\boldsymbol\xi^{(0)},\boldsymbol\vartheta_S^{(0)})$.

\For{$k=0,\ldots,K-1$}

    \State Propose
    $\widetilde{\boldsymbol\xi}$
    by \eqref{proposal};
    calculate $\alpha_q$ by \eqref{shp2}.

    \State Draw $v\sim\mathcal U(0,1)$;
    set $\boldsymbol\xi^{(k+1)}
    =\widetilde{\boldsymbol\xi}$ if $v<\alpha_q$,
    else $\boldsymbol\xi^{(k+1)}
    =\boldsymbol\xi^{(k)}$.

    \State Set
    $\boldsymbol\vartheta_S
    \gets\boldsymbol\vartheta_S^{(k)}$.

    \For{$j=1,\ldots,d+2$}

        \State Propose
        $\widetilde u_j=u_j+h_j\zeta_j$,
        $\zeta_j\sim\mathcal N(0,1)$;
        reflect at $0$ or $1$.

        \State Transform to
        $\widetilde{\boldsymbol\vartheta}_S$;
        calculate $\alpha_\vartheta$ by \eqref{shu}.

        \State Draw $v\sim\mathcal U(0,1)$;
        if $v<\alpha_\vartheta$, set
        $\boldsymbol\vartheta_S
        \gets\widetilde{\boldsymbol\vartheta}_S$.

    \EndFor

    \State Set
    $\boldsymbol\vartheta_S^{(k+1)}
    \gets\boldsymbol\vartheta_S$;
    adjust step sizes during burn-in.

\EndFor

\Statex \rule{0pt}{1.4\baselineskip}%
\textbf{Full posterior sampling}

\For{$k=K_{\mathrm{burn}}+1,\ldots,K$}

    \State Set
    $q^{(k)}=q(\boldsymbol\xi^{(k)})$;
    draw $\boldsymbol s^{(k)}
    \sim\mathcal N(\boldsymbol m_s^{(k)},C_s^{(k)})$
    by \eqref{condi}.

\EndFor

\Ensure Joint posterior samples
$\{(q^{(k)},\boldsymbol\vartheta_S^{(k)},
\boldsymbol s^{(k)})\}_{k=K_{\mathrm{burn}}+1}^{K}$.

\end{algorithmic}
\end{algorithm}

\section{Well-posedness and Stability of the Bayesian Posterior}\label{theo} 

This section establishes the well-posedness of the Bayesian inverse problem and Hellinger stability of the posterior under perturbations in the observed correlations, error covariance and source-prior calibration scale. Our analysis focuses on the two-dimensional case, and its extension to three dimensions is discussed in Remark \ref{3wei}.

Let $X=H^2(\mathbb{S}^1)$ and \(Y=C(\overline\Omega)\). For \(q\in X\), the obstacle boundary is parameterized by
$\Gamma_q=\partial D_q
=\left\{
r_0e^{q(\theta)}(\cos\theta,\sin\theta):
\theta\in[0,2\pi)
\right\}.$
Here \(r_0>0\) is a fixed reference radius. Throughout this section, the analysis is restricted to the admissible shape set \(\mathcal A\) introduced in \autoref{Likelihood and posterior distribution}. We assume that \(\mu_q(\mathcal A)>0\). The following two lemmas establish growth and local Lipschitz estimates for the correlation forward operator \(\mathcal H\):
\begin{lemma}[Growth estimate of the forward operator]
\label{lem:forward-growth}
For every \(\varepsilon>0\), there exists \(M_\varepsilon>0\) such that
\begin{equation}
\label{eq:forward-growth}
\|\mathcal H(q,S)\|_{\Gamma_\eta}
\leq
\exp\left[
\varepsilon\left(
\|q\|_X^2+\|S\|_Y^2
\right)+M_\varepsilon
\right]
\end{equation}
for all \(q\in X\) corresponding to the obstacle configurations under consideration and \(S\in Y\) where
$\|v\|_{\Gamma_\eta}=\|\Gamma_\eta^{-1/2}v\|_2$.
\end{lemma}
\begin{proof}
We adopt the star-combined boundary integral formulation of Spence et al. \cite{Spence2011}
to establish the  estimate for $\mathcal H$.
Let $p_q(\theta)=r_0e^{q(\theta)}(\cos\theta,\sin\theta)$
parameterize $\Gamma_q$ and let $\nu_q$ denote its outward
unit normal. A direct calculation gives
\begin{equation}
\label{eq:star-normal}
p_q(\theta)\cdot\nu_q(\theta)
=
\frac{r_0e^{q(\theta)}}
{\sqrt{1+|q'(\theta)|^2}}.
\end{equation}
Let $\mathscr A_{k,q}$ denote the star-combined boundary
integral operator on $L^2(\Gamma_q)$ which is defined by
\begin{equation}\label{suanzi}
    \mathscr A_{k,q}
=
(x\cdot\nu_q)
\left(\frac12 I+\mathcal D_{k,q}'\right)
+x\cdot\nabla_{\Gamma_q}\mathcal S_{k,q}
-i\left(k|x|+\frac{i}{2}\right)\mathcal S_{k,q},
\end{equation}
here $\mathcal S_{k,q}$ and $\mathcal D_{k,q}'$
denote the Helmholtz single-layer and adjoint double-layer
boundary operators, respectively.
By the coercivity estimate for the star-combined boundary integral operator $\mathscr A_{k,q}$ in ~\cite{Spence2011}, we have
\begin{equation}
\label{eq:star-inverse}
\|\mathscr A_{k,q}^{-1}\|
\leq
\frac{2}{
\inf_\theta p_q(\theta)\cdot\nu_q(\theta)
}\leq
\frac{2}{r_0}e^{\|q\|_\infty}
\sqrt{1+\|q'\|_\infty^2}.
\end{equation}

For $z\in\Omega$, set
$\psi_{q,z}=\partial_\nu G_q(\cdot,z)|_{\Gamma_q}$.
The  corresponding boundary integral equation then takes the form
$\mathscr A_{k,q}\psi_{q,z}=b_{q,z}$
where $b_{q,z}$ is induced by the incident point-source field
$\Phi_k(\cdot,z)$:
\[
b_{q,z}(x)
=
x\cdot\nabla_x\Phi_k(x,z)
-i\left(k|x|+\frac i2\right)\Phi_k(x,z),
\qquad x\in\Gamma_q.
\]
The uniform separation assumption gives
\begin{equation}\label{yao}
\|b_{q,z}\|_{L^2(\Gamma_q)}
\leq
C(1+r_+)|\Gamma_q|^{1/2},
\qquad
r_+=r_0e^{\|q\|_\infty}.
\end{equation}
By  Green representation formula 
\[G_q(x_j,z)
=
\Phi_k(x_j,z)
-
\int_{\Gamma_q}
\Phi_k(x_j,y)\psi_{q,z}(y)\,ds(y),\] 
the Cauchy--Schwarz inequality and the estimates \eqref{eq:star-inverse}\eqref{yao} yield
\[
|G_q(x_j,z)|
\leq
C\left(
1+|\Gamma_q|^{1/2}
\|\psi_{q,z}\|_{L^2(\Gamma_q)}
\right)\leq
C\left(
1+(1+r_+)|\Gamma_q|
\|\mathscr A_{k,q}^{-1}\|
\right).
\]
Since
$|\Gamma_q|
\leq
2\pi r_0e^{\|q\|_\infty}
\sqrt{1+\|q'\|_\infty^2}$,
the Sobolev embedding
$H^2(\mathbb S^1)\hookrightarrow C^1(\mathbb S^1)$
gives
\begin{equation}
\label{eq:green-growth}
\sup_{\substack{1\leq j\leq J\\z\in\Omega}}
|G_q(x_j,z)|
\leq
Ce^{C\|q\|_X}(1+\|q\|_X)^2.
\end{equation}
Consequently, by Young's inequality, for every \(\varepsilon>0\), there exists \(M_\varepsilon>0\) such that
\begin{equation}\label{lei}
    \|\mathcal H(q,S)\|_{\Gamma_\eta}
\leq
C\|S\|_Y
e^{C\|q\|_X}(1+\|q\|_X)^4\leq\exp\left[
\varepsilon\left(
\|q\|_X^2+\|S\|_Y^2
\right)+M_\varepsilon
\right],
\end{equation}
which proves \eqref{eq:forward-growth}.
\end{proof}

\begin{lemma}[Local Lipschitz continuity of the forward operator]
\label{lem:forward-lipschitz}
For every \(R>0\), there exists \(L_R>0\) such that
\begin{equation}
\label{eq:forward-lipschitz}
\|\mathcal H(q_1,S_1)-\mathcal H(q_2,S_2)\|_{\Gamma_\eta}\leq
L_R\left(
\|q_1-q_2\|_X+\|S_1-S_2\|_Y
\right)
\end{equation}
for all \((q_1,S_1),(q_2,S_2)\in X\times Y\) satisfying the geometric assumption of this section and
$\max\left\{
\|q_1\|_X,\|q_2\|_X,
\|S_1\|_Y,\|S_2\|_Y
\right\}\le R.$
\end{lemma}

\begin{proof}
By the linearity of $\mathcal H$ with respect to $S$, we have
\[
\mathcal H(q_1,S_1)-\mathcal H(q_2,S_2)
=
\underbrace{\vphantom{\bigl[ \mathcal H(q_1,S_2)-\mathcal H(q_2,S_2) \bigr]} \mathcal H(q_1,S_1-S_2)}_{\mathrm{I}}
+
\underbrace{
\bigl[
\mathcal H(q_1,S_2)-\mathcal H(q_2,S_2)
\bigr]
}_{\mathrm{II}}.
\]
For   $\mathrm{I}$, the estimate \eqref{lei}  gives
\[
\|\mathcal H(q_1,S_1-S_2)\|_{\Gamma_\eta}\leq
C\|S_1-S_2\|_Y
e^{C\|q_1\|_X}(1+\|q_1\|_X)^4
\leq C_R\|S_1-S_2\|_Y.
\]
For  $\mathrm{II}$, consider a boundary perturbation
$q+\epsilon h$ where $h\in X$, with the associated deformation
field $V_{q,h}=hp_q$.
By \eqref{eq:star-normal} and the Sobolev embedding
$H^2(\mathbb S^1)\hookrightarrow C^1(\mathbb S^1)$,
\begin{equation}\label{jie}
\|V_{q,h}\cdot\nu_q\|_{L^\infty(\Gamma_q)}
\leq C_R\|h\|_X,
\qquad \|q\|_X\leq R.
\end{equation}
By the shape derivative characterization of
\cite[Eqs.~(4.2)--(4.4)]{hohage2025passive},
the derivative
$w_{q,h,z}=\mathrm D_qG_q(\cdot,z)[h]$
satisfies the homogeneous exterior Helmholtz equation
with boundary data
$w_{q,h,z}
=
-(V_{q,h}\cdot\nu_q)
\partial_\nu G_q(\cdot,z)$. 
The Green representation formula then yields
\begin{equation}
\label{eq:green-shape-derivative}
\mathrm D_qG_q(x_j,z)[h]
={}-\int_{\Gamma_q}
(V_{q,h}\cdot\nu_q)(y)\times
\partial_{\nu_y}G_q(x_j,y)
\partial_{\nu_y}G_q(y,z)\,ds(y).
\end{equation}
For \(\xi\in\overline\Omega\cup\{x_1,\ldots,x_J\}\), the boundary integral estimates \eqref{eq:star-inverse}-\eqref{yao} also apply with \(z\) replaced by \(\xi\). Hence,
\begin{equation}
\label{eq:green-normal-bound}
\|\partial_\nu G_q(\cdot,\xi)\|_{L^2(\Gamma_q)}
\leq
\|\mathscr A_{k,q}^{-1}\|
\|b_{q,\xi}\|_{L^2(\Gamma_q)}\leq C_R,
\qquad \|q\|_X\leq R.
\end{equation}
Combining \eqref{jie}-\eqref{eq:green-normal-bound} with the Cauchy--Schwarz inequality gives
\[
\begin{aligned}
|\mathrm D_qG_q(x_j,z)[h]|
&\le \|V_{q,h}\cdot\nu_q\|_{L^\infty(\Gamma_q)}
     \|\partial_\nu G_q(\cdot,x_j)\|_{L^2(\Gamma_q)}\\
&\qquad{}\times \|\partial_\nu G_q(\cdot,z)\|_{L^2(\Gamma_q)}
\le C_R\|h\|_X.
\end{aligned}
\]
Now consider $q_t=(1-t)q_1+tq_2$, $t\in[0,1]$.
Since \(\|q_t\|_X\le R\) and
$e^{q_t(\theta)}
\le
\max\{e^{q_1(\theta)},e^{q_2(\theta)}\}$,
we have \(D_{q_t}\subset D_{q_1}\cup D_{q_2}\). Thus, the intermediate obstacles satisfy the same geometric separation condition. Integrating the shape derivative along this path yields
\begin{equation}
\label{eq:green-lipschitz}
\sup_{\substack{1\leqslant j\leqslant J\\
z\in\overline{\Omega}}}
|G_{q_1}(x_j,z)-G_{q_2}(x_j,z)|
\leq C_R\|q_1-q_2\|_X.
\end{equation}
Using \eqref{eq:green-growth} and
\eqref{eq:green-lipschitz} in the correlation forward operator gives
$\|\mathcal H(q_1,S_2)-\mathcal H(q_2,S_2)\|_{\Gamma_\eta}
\leq C_R\|q_1-q_2\|_X.$
Combining the estimates for $\mathrm{I}$ and $\mathrm{II}$ proves \eqref{eq:forward-lipschitz}.
\end{proof}

\begin{definition}[Hellinger distance]
Let $\nu_1$ and $\nu_2$ be two probability measures absolutely
continuous with respect to a common reference measure $\lambda$.
The Hellinger distance between $\nu_1$ and $\nu_2$ is defined by
\begin{equation}\label{eq:hellinger-definition}
d_{\mathrm{Hell}}(\nu_1,\nu_2)
=
\left(
\frac12\int
\left|
\sqrt{\frac{d\nu_1}{d\lambda}}
-
\sqrt{\frac{d\nu_2}{d\lambda}}
\right|^2
\,d\lambda
\right)^{1/2}.
\end{equation}
\end{definition}

In our Bayesian model, both the error covariance \(\Gamma_\eta\) and the reference intensity \(S_{\mathrm{ref}}\) are estimated from the measurements.  To account for these variations, let \(\mathfrak d=(\boldsymbol y^{\mathrm{obs}},\Gamma_\eta,S_{\mathrm{ref}})\) and define the combined data perturbation by
\[
\delta(\mathfrak d,\mathfrak d')
={}
\|\boldsymbol y^{\mathrm{obs}}-\boldsymbol y^{\mathrm{obs}\prime}\|_2+\|\Gamma_\eta-\Gamma_\eta'\|_{\mathrm{op}}
+|S_{\mathrm{ref}}-S_{\mathrm{ref}}'|.
\]
Denote \(\mu_{\mathrm{full}}^{\mathfrak d}\) and \(\mu^{\mathfrak d}\) for the full and marginal posteriors in  \eqref{fenjie1} and \eqref{34}, respectively, evaluated using the inputs in \(\mathfrak d\). The posterior of \((q,S_h)\) is the pushforward measure \(\Pi_{q,S_h}^{\mathfrak d}=T_\#\mu_{\mathrm{full}}^{\mathfrak d}\) where \(T(q,\boldsymbol\vartheta_S,\boldsymbol s)=(q,S_h)\) and \(S_h\) is given by \eqref{source_nodal_expansion}.
The preceding estimates lead to the following well-posedness and stability result for the Bayesian posterior:

\begin{theorem}[Well-posedness and Hellinger stability of the posterior]
\label{thm:posterior-stability}
Let $\mu_0$ and $\Phi$ be the joint prior and likelihood potential
defined in \eqref{aaa} and \eqref{like}, respectively. Assume \(\mu_q(\mathcal A)>0\) and \(\Gamma_\eta\succeq\epsilon I_{J^2}\), \(S_{\mathrm{ref}}\ge s_*\) for some fixed $\epsilon,s_\ast>0$. Then the posteriors \(\mu_{\mathrm{full}}^{\mathfrak d}\), \(\mu^{\mathfrak d}\) and \(\Pi_{q,S_h}^{\mathfrak d}\) are well defined.
Moreover, for every \(r>0\), there exists \(C_r>0\) such that
\begin{equation}\label{eq:posterior-hellinger}
d_{\mathrm{Hell}}\bigl(\mu_{\mathrm{full}}^{\mathfrak d},
                      \mu_{\mathrm{full}}^{\mathfrak d'}\bigr)
\le C_r\,\delta(\mathfrak d,\mathfrak d')^{1/2},\qquad
d_{\mathrm{Hell}}\bigl(\mu^{\mathfrak d},\mu^{\mathfrak d'}\bigr)
\le C_r\,\delta(\mathfrak d,\mathfrak d')^{1/2},
\end{equation}
and
\begin{equation}\label{nota}
d_{\mathrm{Hell}}\bigl(\Pi_{q,S_h}^{\mathfrak d},
                      \Pi_{q,S_h}^{\mathfrak d'}\bigr)
\le C_r\,\delta(\mathfrak d,\mathfrak d')
\end{equation}
for all such  \(\mathfrak d,\mathfrak d'\) satisfying
$
\max\left\{
\|\boldsymbol y\|_2,\|\boldsymbol y'\|_2,
\|\Gamma_\eta\|_{\mathrm{op}},
\|\Gamma_\eta'\|_{\mathrm{op}},
S_{\mathrm{ref}},S_{\mathrm{ref}}'
\right\}\le r.
$
\end{theorem}

\begin{proof}
Unlike the standard setting with a fixed prior and noise covariance, the present analysis also accounts for the data dependence of \(\Gamma_\eta\) and \(S_{\mathrm{ref}}\). The H\"older estimates \eqref{eq:posterior-hellinger} follow from the stability of the likelihood and data-dependent hyperpriors, while the Gaussian structure of the source intensity prior allows a stronger Lipschitz estimate \eqref{nota} for the posterior of \((q,S_h)\). Details are provided in \autoref{proof}.
\end{proof}

\begin{remark}[Posterior analysis in $\mathbb R^3$]\label{3wei}
    For \(d=3\), use the parametrization \eqref{shape_radial_boundary} and take \(X=H^t(\mathbb S^2)\) with \(3<t<p-1\), \autoref{dingli1} then gives \(\mu_q(X)=1\) and \(X\hookrightarrow C^2(\mathbb S^2)\). Under the same geometric separation condition, the growth and local Lipschitz estimates in Lemma  \ref{lem:forward-growth}--\ref{lem:forward-lipschitz} can be extended using the three-dimensional star-combined formulation \cite{Spence2011}. With these estimates, posterior well-posedness and Hellinger stability follow by the same argument as in \autoref{thm:posterior-stability}.
\end{remark}

\section{Numerical experiments} \label{Numerical_experiments}
In this section, we present numerical experiments  for joint reconstruction in two and three dimensions. The efficiency of the Hessian-informed sampling strategy is further evaluated through comparisons with the standard pCN method.

\subsection{Numerical setting}\label{Numerical setting}
Unless otherwise specified, \(J\) receivers are uniformly distributed on a measurement sphere of radius \(R\). Correlations are estimated from \(M\) independent source realizations, with independent complex Gaussian receiver noise scaled relative to the root-mean-square noise-free field amplitude. The Green function \(G_D\) is computed by boundary integral methods \cite{ColtonKress2019}, using Nystr\"om discretization in two dimensions and collocation boundary elements in three dimensions. The source basis in \eqref{source_nodal_expansion} consists of tensor-product \(Q_1\) functions. Data generation uses finer boundary discretizations and different source quadrature grids from inversion to avoid an inverse crime.

% Unless otherwise specified, \(J\) receivers are uniformly distributed on the measurement surface \(\Gamma\), a sphere of radius \(R\) centered at the origin in \(\mathbb R^d\). The correlation measurements in \eqref{kernel} are approximated using \(M\) independent source realizations. For each realization, independent complex Gaussian noise is added to the receiver field, giving \(\mathbf U_m^\delta=\mathbf U_m+\sigma_\delta\boldsymbol\varepsilon_m\), \(m=1,\ldots,M\). The noise level is specified relative to the root-mean-square amplitude of the noise-free receiver fields. The Green function  is computed using boundary integral methods , with a Nystr\"om discretization in two dimensions and a collocation boundary element discretization in three dimensions.

The shape prior is calibrated using a reference radius and a prescribed $95\%$ pointwise range of radial variations. For a centered Gaussian log-radius perturbation \(\zeta(\omega)\), the condition \(\mathbb P(|\zeta(\omega)|\leq a)\approx0.95\) gives \(\operatorname{Std}[\zeta(\omega)]\approx a/\Phi_N^{-1}(0.975)\), where \(\Phi_N\) is the standard normal distribution function. This determines the scale of the Gaussian prior in \eqref{xianprior}. In two dimensions, we take \(a=\log3\), giving \(\mathbb P(1/3\leq e^{\widetilde q(\theta)}\leq3)=0.95\). In three dimensions, we use a reference sphere of radius \(0.45\) and calibrate the variance from a prescribed $95\%$ pointwise range around this sphere.

For a fixed reference obstacle \(D_{\mathrm{ref}}\), the data determine the source scale
\[
S_{\mathrm{ref}}=\operatorname*{arg\,min}_{a\ge 10^{-6}}
\left\|\mathbf C_M^{\mathrm{obs}}-a\mathbf C(D_{\mathrm{ref}},1)\right\|_{\mathcal W}^{2},
\]
Here \(\mathbf C(D_{\mathrm{ref}},1)\) is the correlation matrix for unit source intensity and \(\|\cdot\|_{\mathcal W}^{2}\) is the weighted norm. The log-uniform hyperprior bounds in \eqref{log} are \(S_0\in[0.01,4]S_{\mathrm{ref}}\) and \(\sigma_S\in[0.05,5]S_{\mathrm{ref}}\) in two dimensions, and \(S_0,\sigma_S\in[0.05,8]S_{\mathrm{ref}}\) in three dimensions. Correlation lengths satisfy \(\ell_r\in[h_r,L_r/2]\), where \(h_r\) is the source-grid spacing and \(L_r\) is the side length of a source block in direction \(r\).
% The hyperprior bounds for \(S_0\) and \(\sigma_S\) in  are scaled using a reference intensity \(S_{\mathrm{ref}}\) estimated from the correlation data. For a fixed reference obstacle \(D_{\mathrm{ref}}\), let \(\mathbf C(D_{\mathrm{ref}},1)\) denote the correlation matrix for unit source intensity on \(\Omega\). By linearity in source intensity, we define
% \[
% S_{\mathrm{ref}}
% =
% \underset{a\geq 10^{-6}}{\arg\min}\,
% \left\|
% \mathbf C_M^{\mathrm{obs}}
% -a\mathbf C(D_{\mathrm{ref}},1)
% \right\|_{\mathcal W}^{2},
% \]
% where \(\|\cdot\|_{\mathcal W}\) is the weighted norm. This provides an intensity scale without knowledge of the true source distribution. In two dimensions, we take \(S_0\in[0.01S_{\mathrm{ref}},4S_{\mathrm{ref}}]\) and \(\sigma_S\in[0.05S_{\mathrm{ref}},5S_{\mathrm{ref}}]\); the three-dimensional example uses \(S_0,\sigma_S\in[0.05S_{\mathrm{ref}},8S_{\mathrm{ref}}]\). The correlation lengths satisfy \(\ell_r\in[h_r,L_r/2]\), \(r=1,\ldots,d\), where \(h_r\) is the source-grid spacing and \(L_r\) is the side length of each source block in the \(r\)-th coordinate direction.
The reference Hessian is regularized by
\begin{equation}\label{chufa}
    \widetilde H_{\mathrm{ref}}
=
V\operatorname{diag}\bigl(\max\{\lambda_j,\tau\}\bigr)V^\top,
\qquad
\tau=\max\{0.25,10^{-8}\lambda_{\max}\},
\end{equation}
Here \(H_{\mathrm{ref}}=V\operatorname{diag}(\lambda_j)V^\top\) and \(\lambda_{\max}=\max_j\lambda_j\). No clipping is required in the experiments below. A 2,000-step pCN pilot and local optimization construct the Gaussian reference. The main sampling comparisons use three chains of 20,000 iterations, with burn-in and thinning specified below; standard pCN uses the same initial states and iteration budget.
% The source basis functions \(\{\psi_j\}_{j=1}^{N_S}\) in 
% \eqref{source_nodal_expansion} are tensor-product \(Q_1\) functions. To avoid an inverse crime, data generation uses a finer obstacle discretization and a source quadrature grid different from that used for inversion. To safeguard against nonpositive or excessively small eigenvalues of the reference Hessian, write \(H_{\mathrm{ref}}=V\operatorname{diag}(\lambda_1,\ldots,\lambda_{d_q})V^\top\) and define

% where \(\lambda_{\max}=\max_j\lambda_j\). All computed Hessians in the experiments below satisfy this bound, so no eigenvalue clipping is required.

% We use 2,000 pCN pilot iterations followed by local optimization to construct the Gaussian reference distribution. We then run three MCMC chains of 20,000 iterations each, with burn-in lengths and thinning intervals specified in each example. Reconstructions are summarized by posterior means and credible regions for the obstacle geometry and credible intervals for the source intensity. For comparison, standard pCN-MCMC targets the same marginalized posterior using the same initial states and iteration counts.  

Following \cite{Vehtari2021}, we adopt the rank-normalized bulk effective sample size (bulk-ESS)  \(>400\) and the convergence diagnostic \(\widehat R<1.01\) as practical diagnostic thresholds.  Diagnostics for the shape coefficients and source hyperparameters use the full post-burn-in chains; those for the source intensity use thinned sequences of conditional posterior means at the source nodes to reduce computational cost. 
%Bulk-ESS measures sampling efficiency by accounting for correlations between samples, while \(\widehat R\) assesses convergence through within-chain and between-chain variability.  

% \subsection{Validation of the observation model}\label{Validation of the observation model}Before presenting the reconstruction results, we first examine the Gaussian approximation in \eqref{bayesian} and the accuracy of the data-driven covariance estimation. Our tests are conducted in  both two and three dimensions, using the same measurement and noise settings as those in \autoref{Reconstruction results}. As these validations are supplementary to the main reconstruction results, we present their details in \autoref{app:observation}.

\subsection{Reconstruction results.}\label{Reconstruction results}

\begin{example}[\textbf{Two-dimensional joint reconstruction}]\label{2Dexample}
We consider star, bean, peanut and mushroom obstacles with two source-intensity functions supported on opposite rectangular strips. We use \(k=4\), \(J=24\) receivers on a circle of radius \(R=3.4\), \(M=5000\) source realizations and 10\% receiver noise. Truncate \eqref{shape_radial_boundary} at Fourier degree six,  giving 13 shape coefficients, and 450 bilinear nodal functions represent the source. The prior \eqref{xianprior} takes \(p=3\), \(\kappa_q=6\), \(m_0=0\), with the remaining variance parameters calibrated as described in \autoref{Numerical setting}. The default Hessian step is \(h=0.01\). We discard the first 5,000 iterations of each chain as burn-in and use every tenth sample thereafter for posterior estimation.

   % We consider four star-shaped obstacle geometries: a five-pointed star, a bean, a peanut and a mushroom, together with two source-intensity functions in \(\mathbb R^2\). The source intensity is supported on two rectangular strips on opposite sides of the obstacle. We take \(k=4\) and \(J=24\) uniformly distributed receivers on a circle of radius \(R=3.4\). The correlation data are generated from \(M=5000\) independent source realizations with $10\%$ receiver noise. The shape representation  is truncated at Fourier degree six, giving 13 coefficients, while the source intensity is represented using 450 bilinear nodal basis functions. For the shape prior , we take \(p=3\), \(\kappa_q=6\) and \(m_0=0\),  The reference Hessian \(H_{\mathrm{ref}}\) is approximated by central finite differences with step size \(h=0.01\), whose influence is examined below. 

    \begin{figure}[htbp]
        \centering
\includegraphics[width=0.8\linewidth]{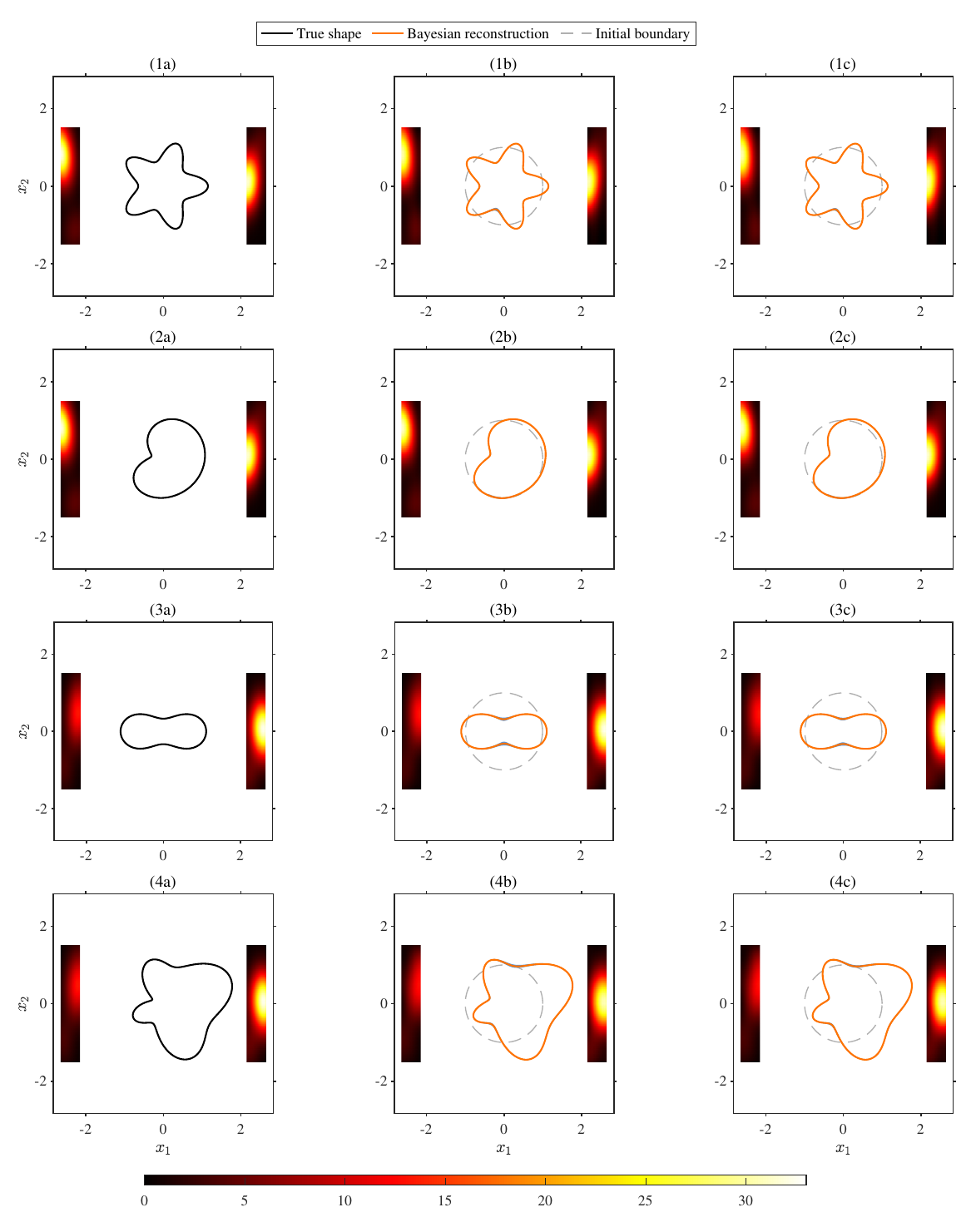}
        \caption{Joint reconstruction of four two-dimensional star-shaped obstacles and source intensities. (1a)--(1c): Star; (2a)--(2c): Bean; (3a)--(3c): Peanut; (4a)--(4c): Mushroom. Left column: true configurations; middle column: Hessian-informed posterior means; right column: pCN-MCMC posterior means.}
        \label{fig:enter-label}
    \end{figure}

Both methods recover the main geometric and source features in   \autoref{fig:enter-label}: shape errors are below \(2.2\%\), differing by at most \(0.1\) percentage points between methods.
 Despite this agreement in reconstruction accuracy, their sampling performance differs substantially. \autoref{2Dtrace} shows traces of the area-equivalent radius \(r_{\mathrm{eq}}=\sqrt{|D|/\pi}\), suggesting faster mixing for the Hessian-informed method. Consistently, \autoref{tab:2d} reports higher minimum bulk-ESS and lower maximum \(\widehat R\) for both the shape coefficients and source conditional mean sequences under the same iteration budget.
   % compares the true configurations with the posterior mean reconstructions obtained by the Hessian-informed method and standard pCN-MCMC in the first, second and third columns, respectively. Both methods recover the main geometric features and spatial variations in source intensity. The relative shape errors are below \(2.2\%\) in all four cases, differing by at most \(0.1\) percentage points between the methods. 

         \begin{figure}[htbp]
         \centering
\includegraphics[width=\linewidth]{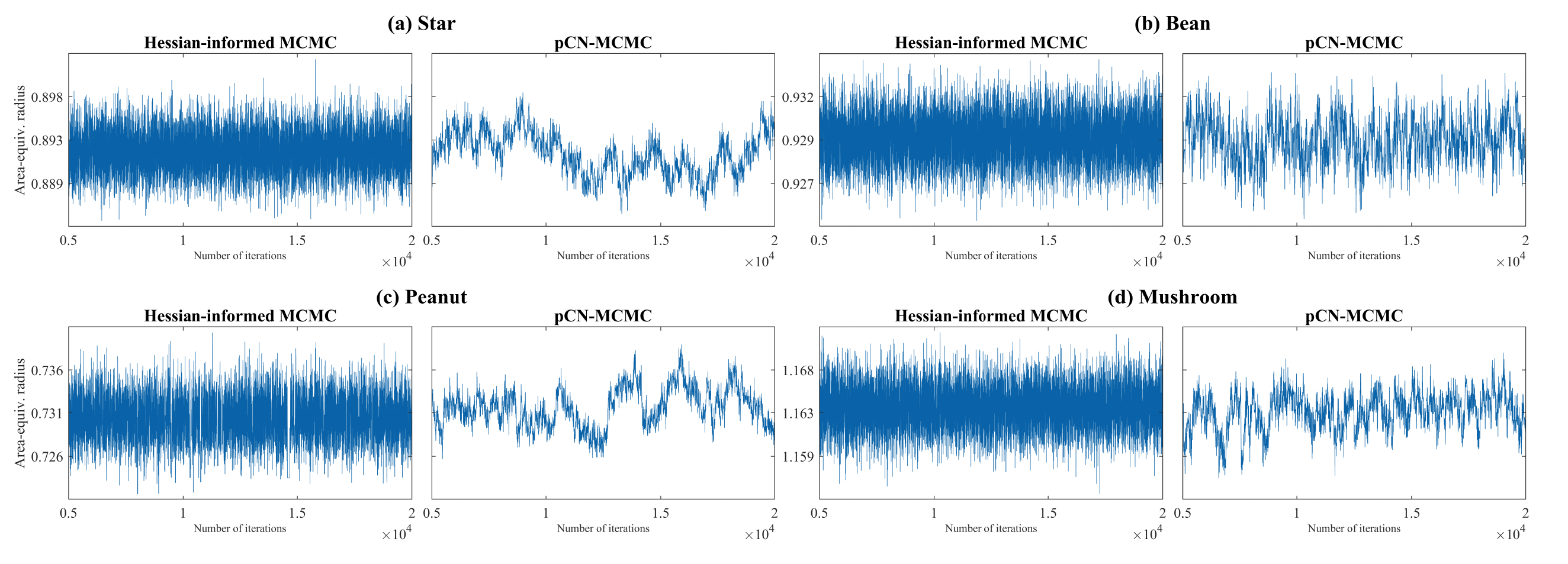}
         \caption{Sampling traces of the area-equivalent radius \(r_{\mathrm{eq}}=\sqrt{|D|/\pi}\) for the (a) star, (b) bean, (c) peanut  and (d) mushroom--shaped  obstacles. Each panel compares the Hessian-informed MCMC (left) and standard pCN-MCMC (right) after burn-in.}
         \label{2Dtrace}
     \end{figure}

\begin{table}[htbp]
\centering
\footnotesize
\renewcommand{\arraystretch}{1.2}

\begin{tabular*}{\linewidth}
{@{\extracolsep{\fill}}cccccc@{}}
\toprule
\multicolumn{1}{c}{\multirow{2}{*}{Obstacle}}
& \multicolumn{1}{c}{\multirow{2}{*}{Method}}
& \multicolumn{2}{c}{Shape}
& \multicolumn{2}{c}{Source intensity} \\
\cmidrule(lr){3-4}
\cmidrule(lr){5-6}
& & Min. ESS & Max. $\widehat R$
    & Min. ESS & Max. $\widehat R$ \\
\midrule

\multirow{2}{*}{Star}
& Hessian-informed
& \textbf{17,943.4} & \textbf{1.0003}
& \textbf{1,252.2} & \textbf{1.0034} \\
& pCN-MCMC
& 22.0 & 1.1087 & 92.4 & 1.0356 \\
\addlinespace[5pt]

\multirow{2}{*}{Bean}
& Hessian-informed
& \textbf{18,849.3} & \textbf{1.0003}
& \textbf{1,308.1} & \textbf{1.0034} \\
& pCN-MCMC
& 42.4 & 1.0674 & 58.4 & 1.0575 \\
\addlinespace[5pt]

\multirow{2}{*}{Peanut}
& Hessian-informed
& \textbf{4,919.9} & \textbf{1.0008}
& \textbf{920.2} & \textbf{1.0080} \\
& pCN-MCMC
& 5.5 & 1.5149 & 19.2 & 1.1148 \\
\addlinespace[5pt]

\multirow{2}{*}{Mushroom}
& Hessian-informed
& \textbf{16,866.8} & \textbf{1.0005}
& \textbf{1,296.4} & \textbf{1.0034} \\
& pCN-MCMC
& 9.8 & 1.2270 & 26.2 & 1.0806 \\

\bottomrule
\end{tabular*}

\caption{Comparison of sampling diagnostics between the Hessian-informed
method and standard pCN-MCMC. The minimum bulk-ESS and maximum
$\widehat R$ are reported for the shape coefficients and
source intensity posterior means.}
\label{tab:2d}
\end{table}

% A suitable range of step sizes can be assessed before sampling by comparing the directional curvature estimates
% $\kappa_h(v)=v^\top H_hv$
% at the same reference point for different values of \(h\). Significant discrepancies between these estimates may indicate that the finite-difference approximation does not accurately capture the local posterior curvature. This provides a practical criterion for identifying a candidate step-size range before running MCMC.

We next examine sensitivity to the finite-difference step size \(h\).  We test $h=0.001,0.005,$ $0.01,0.02$, with reconstruction errors and sampling diagnostics reported in \autoref{tab:2d_fd}.    Across all tests, the minimum bulk-ESS values for the source posterior mean sequences and source hyperparameters are 871 and 901, respectively, with corresponding maximum \(\widehat R\) values of 1.0080 and 1.0085. At \(h=0.01\), the minimum Hessian eigenvalues are 877.61, 1234.20, 157.50 and 857.16 for the star, bean, peanut and mushroom examples, respectively. All sixteen Hessians satisfy the eigenvalue lower bound in
 \eqref{chufa}, so no eigenvalue clipping is required. These results show that reconstruction accuracy remains stable and sampling diagnostics remain satisfactory over the tested step-size range.

\begin{table}[htbp]
\centering
\footnotesize
\renewcommand{\arraystretch}{1.2}

\begin{tabular*}{\linewidth}
{@{\extracolsep{\fill}}cccccc@{}}
\toprule
\multirow{2}{*}{Obstacle}
& \multirow{2}{*}{$h$}
& \multicolumn{2}{c}{Reconstruction error}
& \multicolumn{2}{c}{Shape sampling diagnostics} \\
\cmidrule(lr){3-4}
\cmidrule(lr){5-6}
& & Shape & Source intensity
& Min. ESS & Max. $\widehat R$ \\
\midrule

\multirow{4}{*}{Star}
& 0.001 & 0.826\% & 4.006\% & 18,479 & 1.0002 \\
& 0.005 & 0.826\% & 4.011\% & 18,482 & 1.0002 \\
& 0.01  & 0.824\% & 4.016\% & 17,943 & 1.0003 \\
& 0.02  & 0.822\% & 4.006\% & 14,793 & 1.0003 \\
\addlinespace[5pt]

\multirow{4}{*}{Bean}
& 0.001 & 1.679\% & 2.192\% & 19,304 & 1.0003 \\
& 0.005 & 1.679\% & 2.192\% & 19,259 & 1.0002 \\
& 0.01  & 1.679\% & 2.193\% & 18,849 & 1.0003 \\
& 0.02  & 1.679\% & 2.193\% & 16,632 & 1.0003 \\
\addlinespace[5pt]

\multirow{4}{*}{Peanut}
& 0.001 & 1.151\% & 2.859\% & 11,093 & 1.0004 \\
& 0.005 & 1.155\% & 2.864\% & 6,768 & 1.0004 \\
& 0.01  & 1.152\% & 2.866\% & 4,920 & 1.0008 \\
& 0.02  & 1.133\% & 2.868\% & 1,314 & 1.0050 \\
\addlinespace[5pt]

\multirow{4}{*}{Mushroom}
& 0.001 & 2.174\% & 5.865\% & 19,235 & 1.0003 \\
& 0.005 & 2.173\% & 5.867\% & 19,040 & 1.0003 \\
& 0.01  & 2.174\% & 5.868\% & 16,867 & 1.0005 \\
& 0.02  & 2.174\% & 5.862\% & 12,809 & 1.0005 \\

\bottomrule
\end{tabular*}

\caption{Sensitivity of the Hessian-informed method to the
finite-difference step size $h$. Relative reconstruction errors
are reported for the obstacle shapes and source intensities,
together with the minimum bulk-ESS and maximum $\widehat R$
for the shape coefficients.}
\label{tab:2d_fd}
\end{table}

\end{example}

\begin{example}[\textbf{Three-dimensional joint reconstruction}]\label{3Dexample}
 We next consider an  example in $\mathbb R^3$. The source intensity is supported on two disjoint rectangular boxes on opposite sides of the obstacle. We use \(k=4\), \(J=32\) approximately uniform receivers on a sphere of radius \(R=4\), \(M=10000\) realizations and 10\% receiver noise. The log-radius is expanded  up to degree four, giving 25 shape coefficients, with 686 source coefficients. The shape prior  \eqref{xianprior} uses \(p=3\), \(\kappa_q=2\), \(\tau_q=5.8043\), \(m_0=-2.8306\) and \(\delta_0=0.5420\). Data generation and inversion use 1280 and 320 boundary elements, respectively. We discard the first 8,000 iterations of each chain as burn-in and use every fifth sample thereafter. The Hessian is approximated using a finite-difference step size of \(h=0.01\). Its minimum eigenvalue is 4.469, exceeding the threshold of 0.25 in \eqref{chufa}, so no eigenvalue clipping is required.
 
 Figures \ref{fig:3D1}-\ref{fig:3D3} show recovery of the geometry and main source features. The source peaks are lower and broader, with approximately 15\% peak underestimation versus at most \(5.5\%\) in two dimensions. This may reflect the trade-off between peak and surrounding intensities in the integral correlation map. 
 \autoref{tab:3d} compares the sampling diagnostics using the same criteria as in Example  \ref{2Dexample}. Our proposed method meets the diagnostic thresholds for all three parameter groups. The traces in 
\autoref{3Dtrace} further illustrate improved mixing for the obstacle geometry and source intensity relative to standard pCN-MCMC. \autoref{tab:computational_efficiency} compares computational costs and effective sampling rates across the five 2D/3D cases. Under the same iteration budget and comparable  total runtimes  including setup and sampling, our Hessian-informed method yields more effective samples per second for the shape coefficients and source posterior mean sequences in all five cases.
 
 % The obstacle geometry and the main spatial features of the source intensity are well recovered. The source-intensity slices at \(z=0\) and \(y=0\) in Figure \ref{fig:3D3} show that the reconstructed peaks are lower and broader than the true peaks. The maximum intensity is underestimated by approximately \(15\%\), compared with at most \(5.5\%\) in the two-dimensional examples. This may reflect the integral nature of the correlation measurements: a lower peak accompanied by higher surrounding intensity can produce similar data, making peak amplitudes harder to determine than their locations.

   \begin{figure}[htbp]
        \centering
\includegraphics[width=0.8\linewidth]{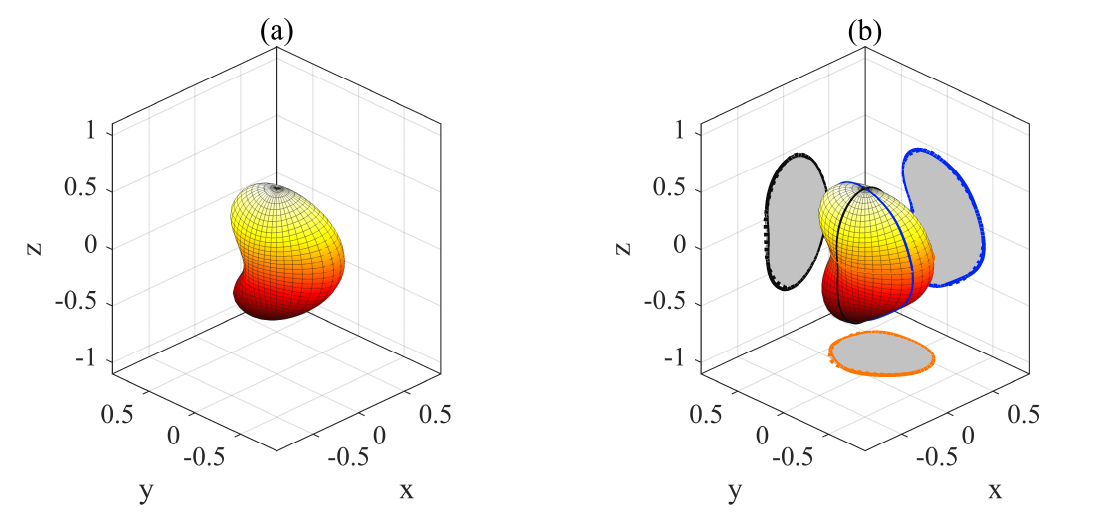}
        \caption{Three-dimensional reconstruction of the bean-shaped obstacle. (a) True obstacle. (b) Posterior mean reconstruction and true and reconstructed cross-sectional boundaries displayed on three offset planes.}
        \label{fig:3D1}
    \end{figure}

      \begin{figure}[htbp]
        \centering
\includegraphics[width=0.8\linewidth]{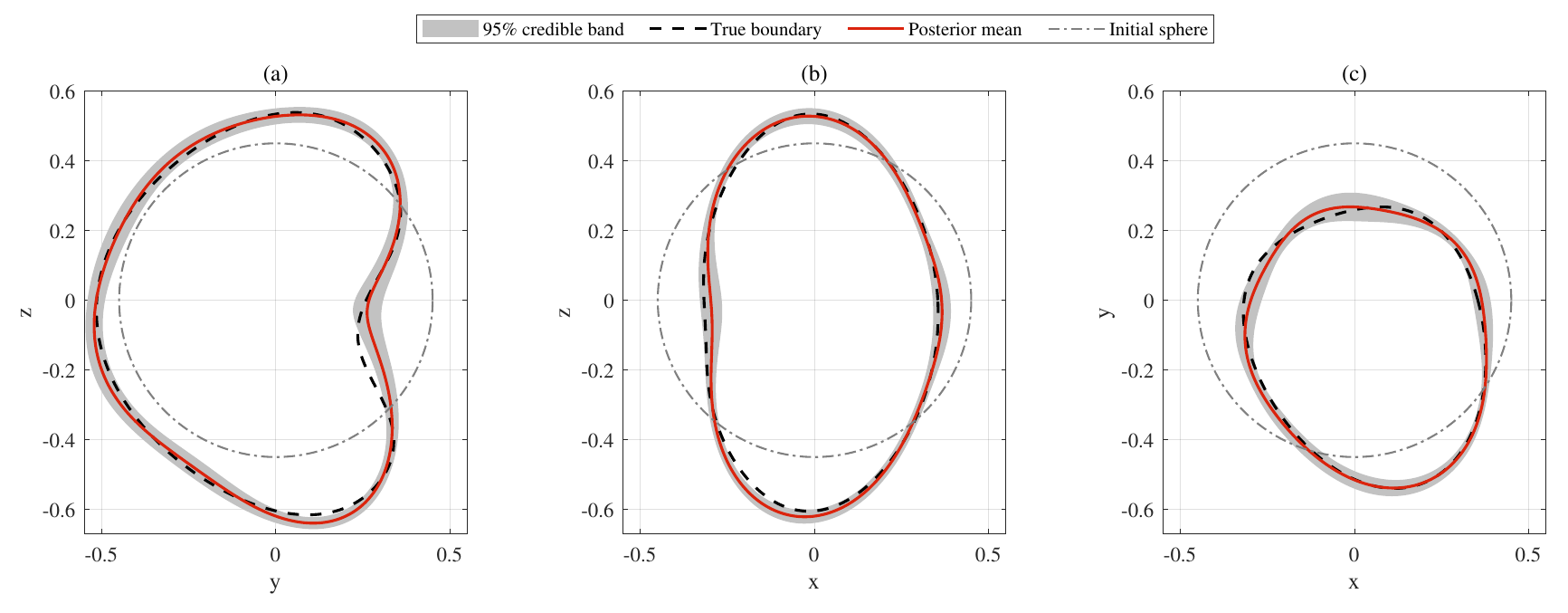}
        \caption{Cross-sectional reconstructions of the three-dimensional bean-shaped obstacle on the planes (a) \(x=0\), (b) \(y=0\) and (c) \(z=0\). Black dashed lines: true boundaries; red solid lines: posterior means; gray shaded regions: $95\%$  credible bands; gray dash-dotted lines: reference sphere.}
        \label{fig:3D2}
    \end{figure}

      \begin{figure}[htbp]
        \centering
\includegraphics[width=0.9\linewidth]{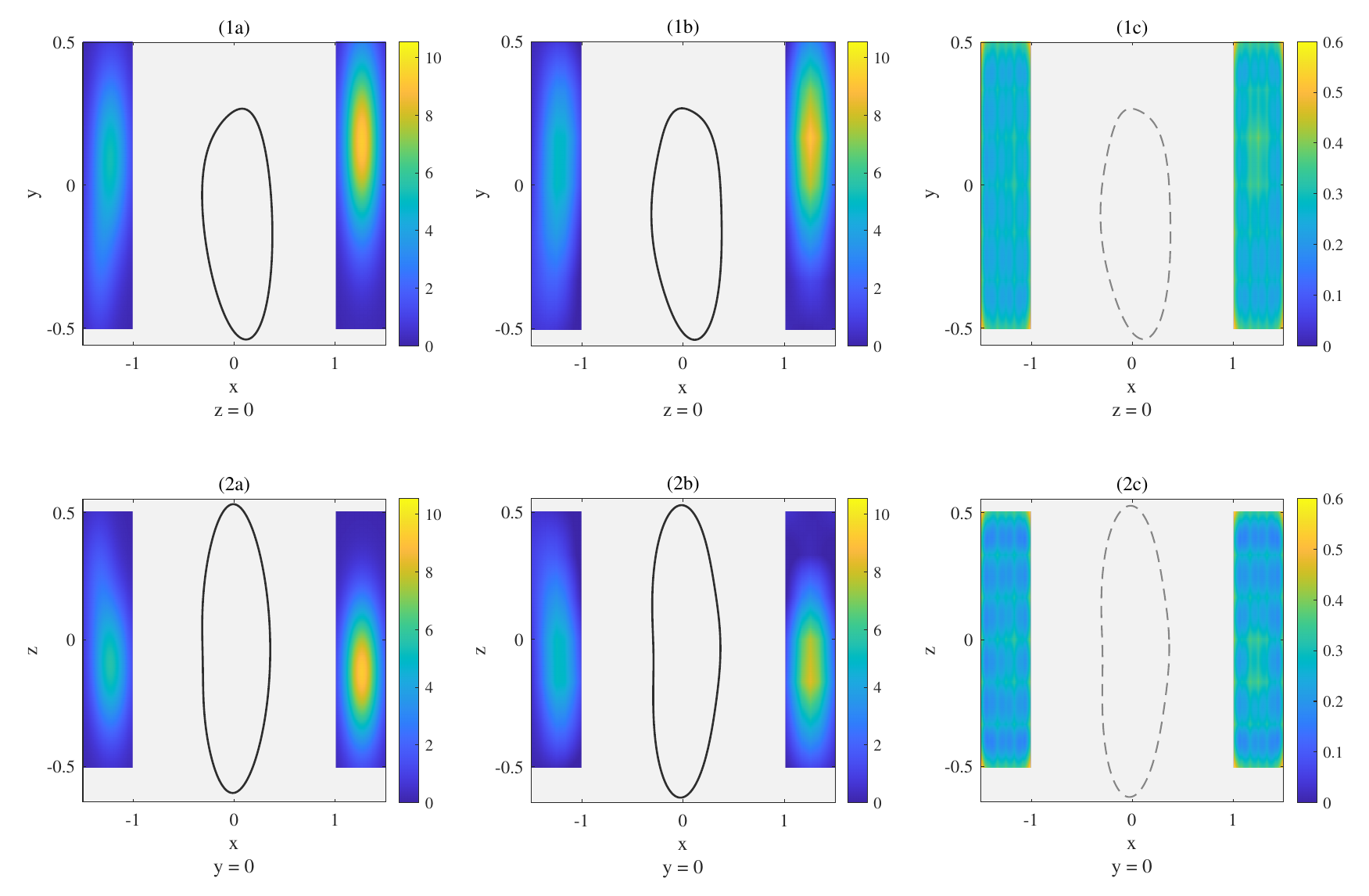}        \caption{Reconstruction of the three-dimensional source intensity on the planes \(z=0\) (top row) and \(y=0\) (bottom row). From left to right: true intensity, posterior mean and posterior standard deviation.}
        \label{fig:3D3}
    \end{figure}

    \begin{figure}[htbp]
        \centering
\includegraphics[width=0.9\linewidth]{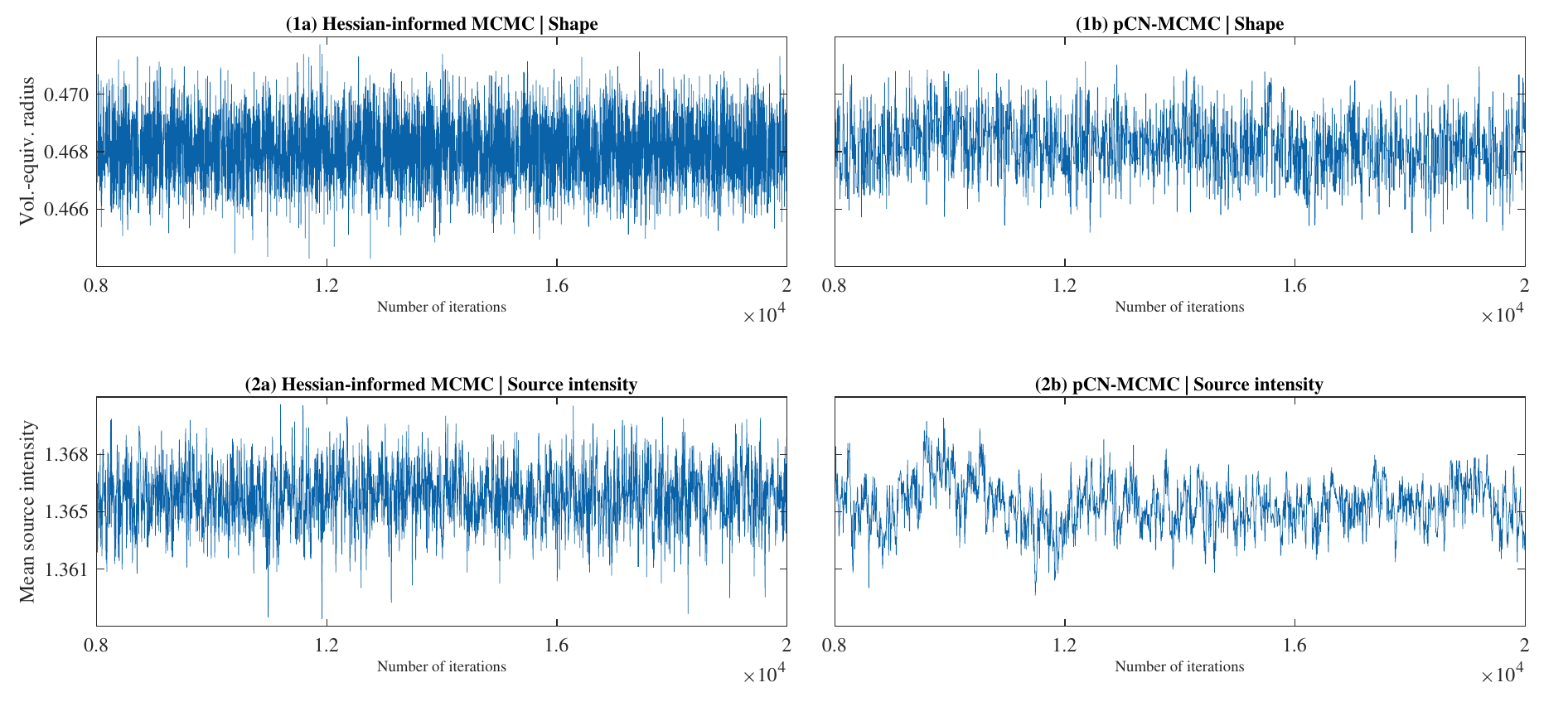}        \caption{Sampling traces for the three-dimensional bean example. (1a)--(1b): Volume-equivalent radius \(r_{\mathrm{eq}}=(3|D|/(4\pi))^{1/3}\); (2a)--(2b): mean source intensity. Left column: Hessian-informed MCMC; right column: pCN-MCMC.}
        \label{3Dtrace}
    \end{figure}

\begin{table}[htbp]
\centering
\small
\setlength{\tabcolsep}{2pt}
\begin{tabular*}{\linewidth}{@{\extracolsep{\fill}}lccccc@{}}

\toprule
\multirow{2}{*}{Example}
& \multirow{2}{*}{Setup (min)}
& \multirow{2}{*}{Sampling (min)}
& \multirow{2}{*}{Total (min)}
& \multicolumn{2}{c}{Min. bulk-ESS/s} \\
\cmidrule(lr){5-6}
& & & & Shape & Source intensity \\
\midrule
2D Star
& 3.1/1.3
& 42.6/40.5
& 45.6/41.8
& 6.554/0.00876
& 0.457/0.0368 \\
\addlinespace[5pt]
2D Bean
& 2.7/1.4
& 41.3/45.2
& 44.0/46.6
& 7.132/0.0152
& 0.495/0.0209 \\
\addlinespace[5pt]
2D Peanut
& 2.9/1.3
& 41.5/40.9
& 44.4/42.3
& 1.848/0.00218
& 0.346/0.00757 \\
\addlinespace[5pt]
2D Mushroom
& 2.7/1.4
& 45.3/47.5
& 48.0/48.8
& 5.850/0.00334
& 0.450/0.00896 \\
\addlinespace[5pt]
3D Bean
& 28.1/11.3
& 323.9/322.7
& 352.1/334.0
& 0.249/0.000180
& 0.0378/0.000270 \\
\bottomrule
\end{tabular*}
\caption{Comparison of computational costs and sampling
efficiency between the Hessian-informed method and standard
pCN-MCMC in two and three dimensions. Each entry is
reported as Hessian-informed/pCN-MCMC. The total runtime
includes the preparation and sampling stages. The minimum
bulk-ESS per second is reported for the shape coefficients
and posterior  means of the source coefficients.}
\label{tab:computational_efficiency}
\end{table}

To assess the effect of relaxing the nonnegativity constraint
in Remark \autoref{rem:source_positivity}, we examine the relative magnitude
of the negative part of each posterior source sample, defined by
\[
\rho(S_h)=
\frac{\|\max(-S_h,0)\|_{L^2(\Omega)}}
{\|S_h\|_{L^2(\Omega)}}.
\]
For the two-dimensional star, bean, peanut and mushroom
examples, the median values of $\rho(S_h)$ are
$0.47\%$, $0.35\%$, $0.25\%$ and $0.13\%$, respectively,
with 95th percentiles of $1.34\%$, $1.09\%$, $0.86\%$
and $0.65\%$.
For the three-dimensional bean example, the median and
95th percentile are $3.394\%$ and $4.475\%$, respectively.
Setting negative sample values to zero before computing the posterior mean changes the relative source reconstruction errors by at most \(0.031\) percentage points in two dimensions and approximately \(0.29\) percentage points in three dimensions. Thus, this projection has little effect on the reconstruction errors in the tested examples.

\begin{table}[!t]
\centering
\small
\begin{tabular*}{\linewidth}{@{\extracolsep{\fill}}ccccccc@{}}
\toprule
\multirow{2}{*}{Method}
& \multicolumn{2}{c}{Shape}
& \multicolumn{2}{c}{Source intensity}
& \multicolumn{2}{c}{Source hyperparameters} \\
\cmidrule(lr){2-3}
\cmidrule(lr){4-5}
\cmidrule(lr){6-7}
& Min. ESS & Max. $\widehat R$
& Min. ESS & Max. $\widehat R$
& Min. ESS & Max. $\widehat R$ \\
\midrule
Hessian-informed
& $\mathbf{5263.8}$ & $\mathbf{1.0011}$
& $\mathbf{798.9}$ & $\mathbf{1.0081}$
& 547.0 & 1.0096 \\
\addlinespace[5pt]
pCN-MCMC
& 3.6 & 2.5883
& 5.4 & 1.5292
& $\mathbf{667.0}$ & $\mathbf{1.0073}$ \\
\bottomrule
\end{tabular*}
\caption{Comparison of sampling diagnostics between the
Hessian-informed method and standard pCN-MCMC in three
dimensions. The minimum bulk-ESS and maximum $\widehat R$
are reported for the shape coefficients, source intensity
posterior means and source hyperparameters.}
\label{tab:3d}
\end{table}
    
\end{example}

\begin{example}[\textbf{Role of Gaussian marginalization}]\label{maginalex}
    To examine the role of Gaussian marginalization, we take two-dimensional bean and peanut obstacles as examples to compare two approaches for posterior sampling. In Algorithm \ref{alg:hessian_mcmc}, the source coefficients \(\boldsymbol s\) are integrated out analytically so that MCMC samples only the shape \(q\) and source hyperparameters \(\boldsymbol{\vartheta}_S\) from the marginal posterior \eqref{34}. For comparison, we also consider an augmented approach in which the source coefficients are sampled together with the shape and hyperparameters. After each update of \(q\) and \(\boldsymbol{\vartheta}_S\), the source coefficients are drawn directly from their Gaussian posterior using an exact Gibbs update:
\[
\boldsymbol s^{(n+1)}
\sim\mathcal N\bigl(
\boldsymbol m_s(q^{(n+1)},\boldsymbol{\vartheta}_S^{(n+1)}),
C_s(q^{(n+1)},\boldsymbol{\vartheta}_S^{(n+1)})
\bigr),
\]
where \(\boldsymbol m_s\) and \(C_s\) are given in \eqref{condi}.  Both approaches use the same observations, priors, Hessian-informed shape proposal construction and sampling budget as Example  \ref{2Dexample}.

\begin{table}[htbp]
\centering
\footnotesize
\resizebox{\linewidth}{!}{%
\begin{tabular}{@{}ccccccccccc@{}}
\toprule
\multirow{2}{*}{Obstacle}
& \multirow{2}{*}{Method}
& \multicolumn{2}{c}{Relative error (\%)}
& \multicolumn{2}{c}{Shape}
& \multicolumn{2}{c}{Source intensity}
& \multicolumn{2}{c}{Source hyperparameters}
& \multirow{2}{*}{Time (min)} \\
\cmidrule(lr){3-4}
\cmidrule(lr){5-6}
\cmidrule(lr){7-8}
\cmidrule(lr){9-10}
& & Shape & Source
& Min. ESS & Max. $\widehat R$
& Min. ESS & Max. $\widehat R$
& Min. ESS & Max. $\widehat R$ & \\
\midrule
\multirow{2}{*}{Bean}
& Marginalized
& 1.681 & 2.190
& $\mathbf{19711}$ & $\mathbf{1.00027}$
& $\mathbf{1316}$ & $\mathbf{1.0048}$
& $\mathbf{1124}$ & $\mathbf{1.0042}$
& 31.31 \\
&  Gibbs
& 1.682 & 2.218
& 9229 & 1.00070
& 115 & 1.0263
& 91 & 1.0287
& 28.58 \\
\addlinespace[5pt]
\multirow{2}{*}{Peanut}
& Marginalized
& 1.156 & 2.872
& $\mathbf{6482}$ & $\mathbf{1.00043}$
& $\mathbf{948}$ & $\mathbf{1.0040}$
& $\mathbf{1065}$ & $\mathbf{1.0033}$
& 37.08 \\
& Gibbs
& 1.144 & 2.883
& 4790 & 1.00058
& 55 & 1.0535
& 51 & 1.0642
& 34.36 \\
\bottomrule
\end{tabular}%
}
\caption{Comparison of Gaussian marginalization and augmented
Gibbs sampling for the two-dimensional bean and peanut
obstacles. The minimum bulk-ESS and maximum $\widehat R$
are reported for the shape coefficients, source intensity
posterior means and source hyperparameters. The reported
times cover the online sampling of three chains.}
\label{tab:marginalization}
\end{table}

 \autoref{tab:marginalization} shows that  both approaches achieve comparable reconstruction accuracy and satisfactory sampling diagnostics for the shape coefficients, whereas only the marginalized approach meets the recommended criteria for the source intensity and source hyperparameters. Despite slightly longer runtimes, Gaussian marginalization yields more effective samples per unit computational time, demonstrating its advantage in posterior sampling beyond reducing the number of sampled parameters. 
\end{example}

\begin{example}[\textbf{Uncertainty quantification under limited observations}]\label{limitedex}
We further examine the effects of receiver aperture and the number of source realizations on reconstruction and posterior uncertainty.
     We take the two-dimensional star and mushroom-shaped obstacles as examples. We compare \(J=24\)  receivers on the full circle with the same number on the upper semicircle at angles in \([0,\pi]\), retaining all other settings  unchanged in Example \ref{2Dexample}. \autoref{limited1} compares the posterior mean boundaries and their $95\%$ credible bands obtained from the two different  observation configurations.

 \begin{figure}[htbp]
        \centering
\includegraphics[width=0.8\linewidth]{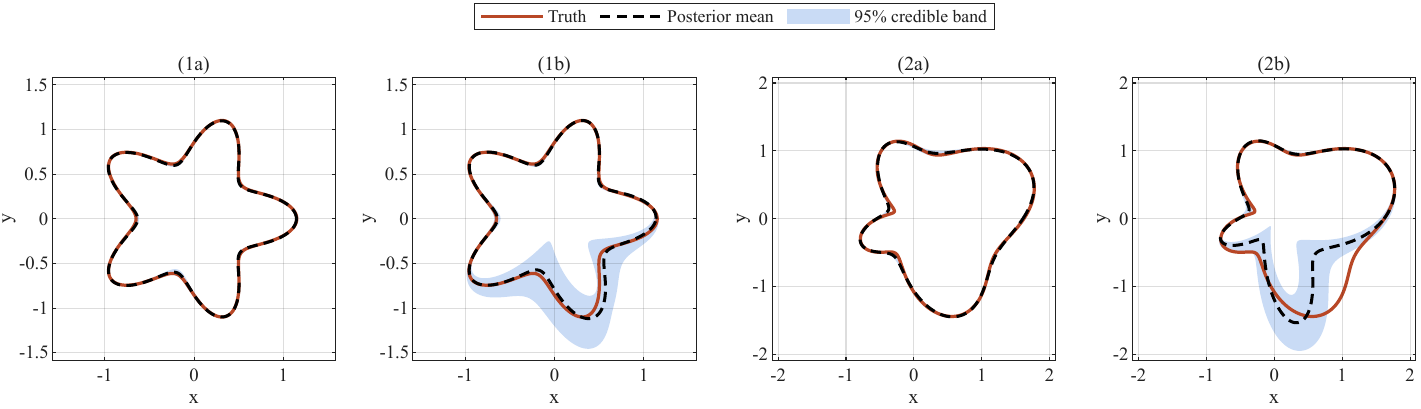}
        \caption{Posterior mean boundaries and 95\% radial credible bands for the star (left two panels) and mushroom (right two panels) obstacles under full-aperture (first and third panels) and limited-aperture (second and fourth panels) measurements. Red solid curves: true boundaries; black dashed curves: posterior means; blue shaded regions: 95\% radial credible bands.}
        \label{limited1}
    \end{figure}

\begin{figure}[htbp]
        \centering
\includegraphics[width=0.8\linewidth]{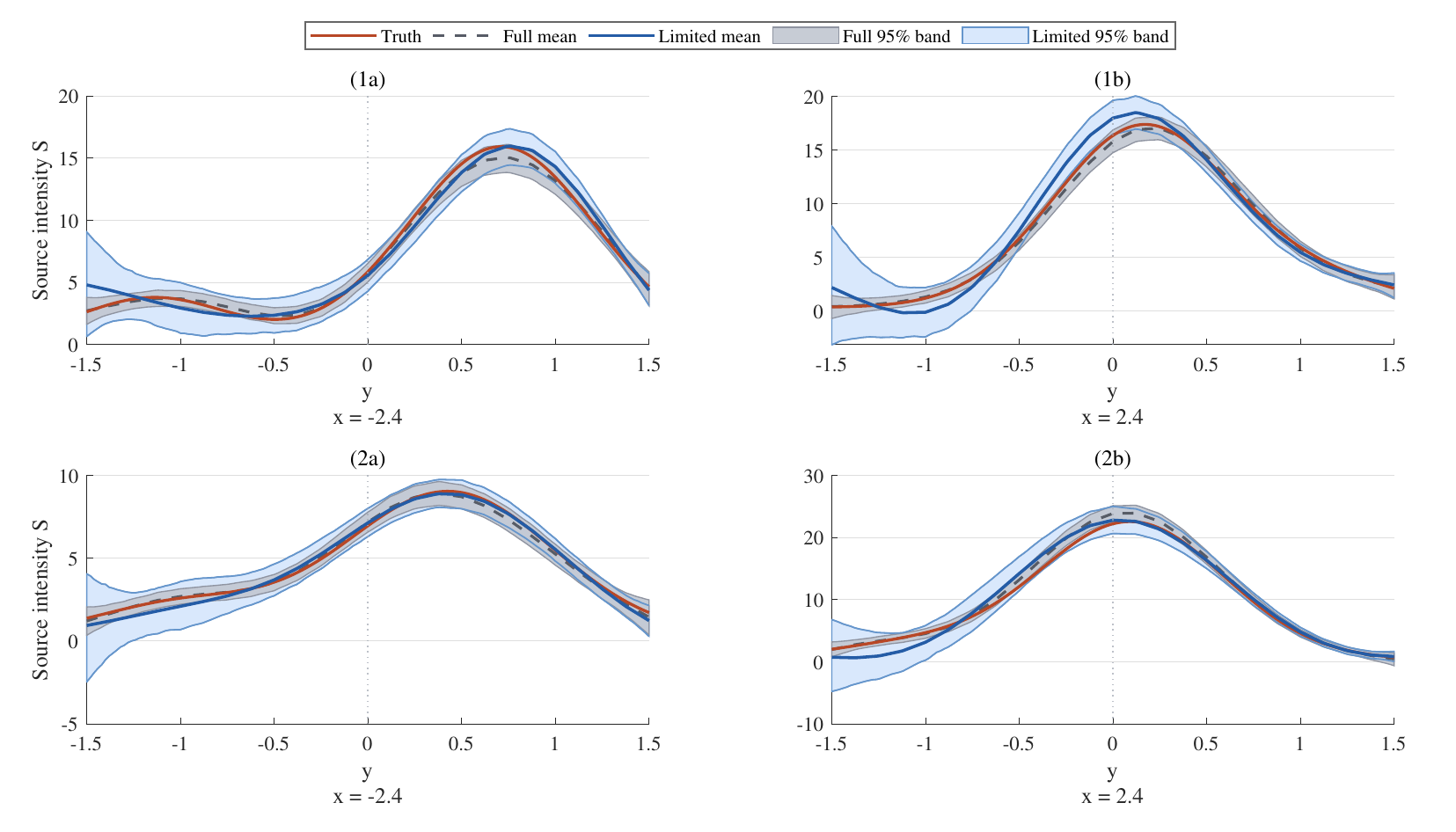}
        \caption{Posterior mean source intensity profiles and  $95\%$ credible intervals for the star (top row) and mushroom (bottom row) examples along \(x=-2.4\) (left column) and \(x=2.4\) (right column). Red solid curves: true source intensities; black dashed curves: full-aperture posterior means; blue solid curves: limited-aperture posterior means; gray shaded regions: full-aperture $95\%$ credible intervals; blue shaded regions: limited-aperture $95\%$ credible intervals.}
        \label{limited2}
    \end{figure}

Under limited-aperture measurements, the upper portions of the obstacle boundaries remain well reconstructed, whereas the credible bands become noticeably wider along the lower portions.  \autoref{limited2} compares the posterior mean source intensity profiles and their 95\% credible intervals along \(x=-2.4\) and \(x=2.4\) under full- and limited-aperture measurements.  This demonstrates that restricting the observation aperture increases posterior uncertainty, particularly in regions that are less constrained by the available measurements.

\begin{figure}[htbp]
        \centering
\includegraphics[width=0.9\linewidth]{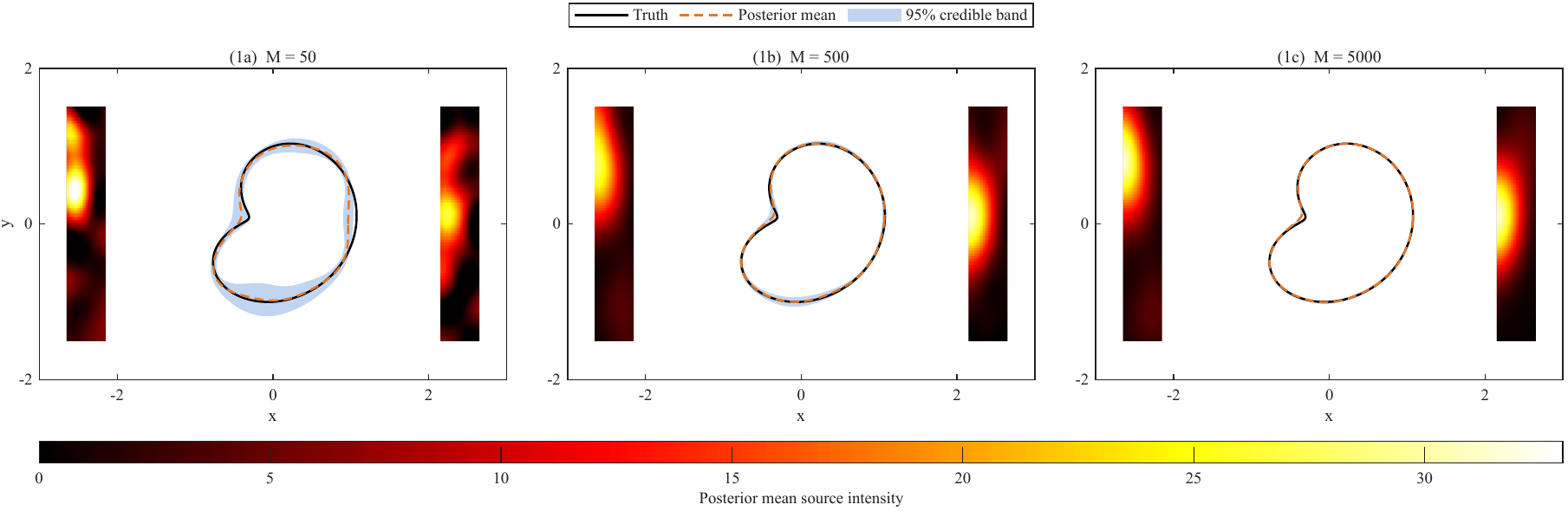}
        \caption{Joint reconstruction of the obstacle geometry and source intensity for \(M=50,500,\) and \(5000\) (left to right). Shaded regions indicate the $95\%$ credible bands for the obstacle boundary.}
        \label{limited3}
    \end{figure}

    \begin{figure}[htbp]
        \centering
\includegraphics[width=\linewidth]{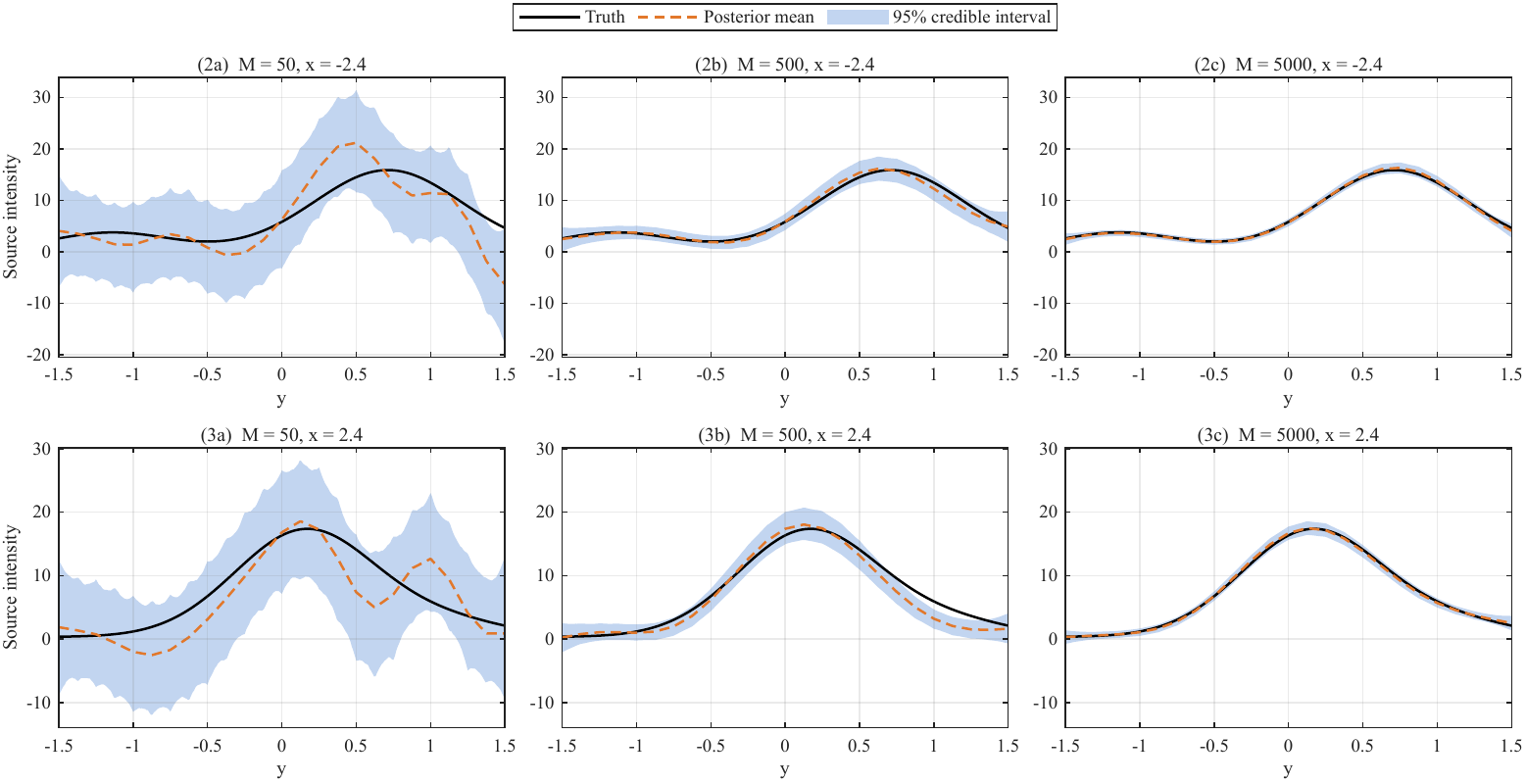}
        \caption{Source-intensity profiles with pointwise $95\%$ credible intervals for \(M=50,500,\) and \(5000\) (left to right). Top: \(x=-2.4\); bottom: \(x=2.4\).}
        \label{limited4}
    \end{figure}

To further investigate the effect of limited observations, we take  2D bean-shaped obstacle as an example and vary the number of source realizations as \(M=50,500, 5000\), while keeping the remaining measurement and noise settings unchanged.  \autoref{limited3} presents the posterior mean boundaries together with $95\%$ credible bands, while \autoref{limited4} shows the source-intensity profiles and pointwise $95\%$ credible intervals along \(x=-2.4\) and \(x=2.4\). For \(M=50\) and \(M=500\), the minimum bulk-ESS values for the shape parameters are 808 and 13,204, respectively, while those for the source conditional means are 1,146 and 1,126. The maximum \(\widehat R\) is 1.0042 in both cases, indicating satisfactory convergence of the three independent chains. Even for \(M=50\), the main obstacle geometry is reasonably recovered, whereas the source-intensity profiles exhibit noticeable deviations and local fluctuations. The accompanying broad credible regions reveal the uncertainty in these reconstructions, which decreases as \(M\) increases and the estimates approach the true solutions. These results illustrate how posterior uncertainty helps assess the reliability of joint reconstruction under limited observations.
\end{example}

\begin{example}[Reconstruction of multiple obstacles]\label{example5} We further consider an extension example involving multiple disjoint obstacles, where the number of obstacles is not known in advance. To estimate this number from the correlation measurements, we compare different candidate configurations using Bayesian model evidence. The Gaussian marginalization developed in \autoref{Gaussian marginalization and posterior formulation} allows us to use the marginal likelihood potential derived in \eqref{32} within the same Bayesian framework. For a given number \(K\) of obstacles, the model evidence is defined by
\[
\begin{aligned}
Z_K
=p(\boldsymbol y^{\mathrm{obs}}\mid K)
&=\int
p(\boldsymbol y^{\mathrm{obs}}\mid\boldsymbol q_K,\boldsymbol\vartheta_S,K)
\,\mu_{q,K}(d\boldsymbol q_K)
\,\pi_\vartheta(d\boldsymbol\vartheta_S)\\
&\propto\int
\exp\left[-\Phi_{\mathrm{marg}}(\boldsymbol q_K,\boldsymbol\vartheta_S;\boldsymbol y^{\mathrm{obs}})\right]
\,\mu_{q,K}(d\boldsymbol q_K)
\,\pi_\vartheta(d\boldsymbol\vartheta_S),
\end{aligned}
\]
where \(\boldsymbol q_K\) collects the geometric parameters of the \(K\) obstacles and \(\mu_{q,K}\) denotes their prior distribution. For each candidate \(K\), we construct \(\mu_{q,K}\) following the Gaussian log-radius prior construction in \autoref{Shape prior construction and regularity}, with reference radius \(0.4\) and Gaussian base priors \(\mathcal N(0,0.8^2I_2)\) for the unknown centers. By integrating over the obstacle geometries and source hyperparameters, \(Z_K\) accounts for their uncertainty and provides a Bayesian criterion for comparing different obstacle counts. The posterior probability of \(K\) is then given by
$p(K\mid\boldsymbol y^{\mathrm{obs}})
=
\frac{Z_Kp(K)}
{\displaystyle\sum_{K'\in\mathcal K}Z_{K'}p(K')}.$
 \begin{figure}[htbp]
        \centering
\includegraphics[width=\linewidth]{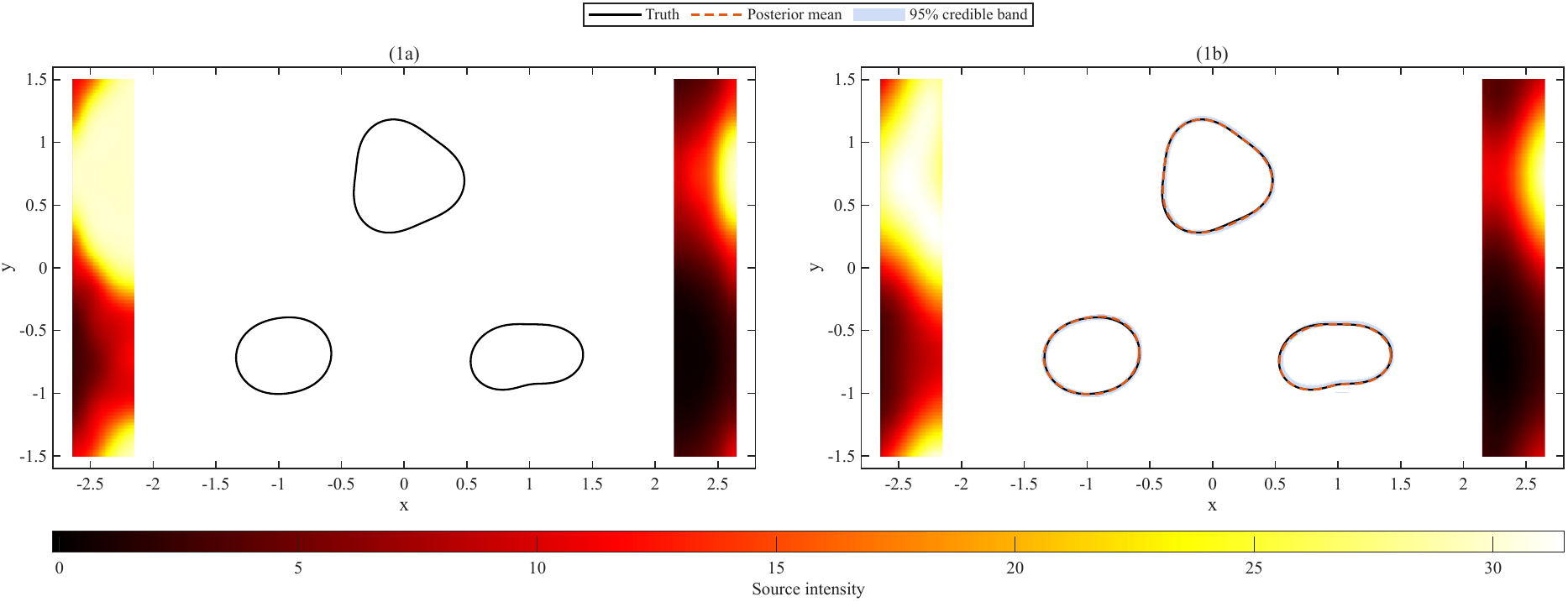}
        \caption{Simultaneous reconstruction of multiple sound-soft obstacles and source intensity. (1a) True obstacle boundaries and source intensity. (1b) Posterior mean reconstruction with $95\%$ credible bands for the obstacle boundaries.}
        \label{ex5}
    \end{figure}
 In this example, we consider the reference configuration shown in \autoref{ex5} (1a) where three disjoint  obstacles are present. To estimate the number of obstacles from the correlation measurements, we consider the candidate set \(\mathcal K=\{1,2,3,4\}\) with equal prior probabilities. The estimated negative log model evidence values are \(14956.57\), \(9481.54\), \(341.69\) and \(354.29\), respectively. The smallest value is achieved at \(K=3\), consistent with the true number of obstacles. We therefore select \(K=3\) for the subsequent Bayesian reconstruction.

 With the selected obstacle count, the proposed Bayesian sampling method is applied to jointly reconstruct the obstacle boundaries and source intensity. The first 5,000 iterations of each chain are discarded as burn-in. As shown in \autoref{ex5} (1b), the posterior mean boundaries closely match the true geometries, with relative boundary errors of 1.30\%, 1.11\% and 1.33\%, respectively. The reconstructed source intensity achieves a relative \(L^2\) error of 5.91\%, while the 95\% credible bands quantify the uncertainty in the recovered boundaries. The sampling diagnostics also indicate satisfactory convergence, with all \(\widehat R\) values below 1.001 and a minimum bulk ESS exceeding 3,900. This example further illustrates the potential of the proposed Bayesian framework for reconstructing multiple obstacles and source intensity.

\end{example}

%%%%%%%%%%%%%%%%%%%%%%%%%%%%%%%%%%%%%%%%%%%%%%%%%%%%%%%%%%%%%%%%%%%%%%%%%

\section{Concluding remarks}
\label{Concluding remarks}
This paper has investigated a passive inverse scattering problem involving a more general random source model, aiming to recover both the sound-soft obstacle geometry and spatially varying source intensity from near-field correlation data. Since the classical Helmholtz--Kirchhoff reduction under uniform illumination does not apply in this setting, we directly incorporate the source intensity into the correlation model and study this joint inverse problem within a Bayesian framework. A central challenge in this setting is the coupled influence of the two unknowns on the observations, which complicates their simultaneous posterior inference. To address this difficulty, we analytically marginalize the source coefficients to obtain a reduced posterior and employ Hessian-informed MCMC for efficient geometry sampling, while recovering source uncertainty through subsequent Gaussian posterior sampling. On the theoretical side, we establish regularity of the shape and source priors, together with the well-posedness and Hellinger stability of the full and marginalized posterior distributions. The stability analysis further accounts for perturbations in the observed correlations, data-driven error covariance and source-prior calibration scale. Numerical experiments in two and three dimensions demonstrate effective joint reconstruction and uncertainty quantification, with substantially improved sampling efficiency over standard pCN-MCMC. Comparisons with Gibbs sampling also confirm the computational benefits of our Gaussian marginalization. Further research will focus on improving posterior sampling efficiency for general non-star-shaped geometries and broader classes of multi-obstacle configurations.

\appendix\label{appendix}
\section{Proof of \autoref{thm:posterior-stability}}\label{proof}
\begin{proof}
   Denote \(u=(q,\boldsymbol{\vartheta}_S,\boldsymbol s)\). Let   \((\boldsymbol y',\Gamma')\) be the observation–covariance pairs in \(\mathfrak d\) and \(\mathfrak d'\), respectively.
By Lemma \ref{lem:forward-lipschitz} , the forward operator $\mathcal H$ is continuous
with respect to $(q,S)$, and hence the likelihood potential \(\Phi(\cdot;\boldsymbol y,\Gamma)\) is \(\mu_0\)-measurable. The normalizing constant of the full posterior \(\mu_{\mathrm{full}}^{\mathfrak d}\) satisfies
$Z_{\mathrm{full}}=\int\mathbf1_{\mathcal A}(q)e^{-\Phi(\boldsymbol u;\boldsymbol y,\Gamma)}\,\mu_0(d\boldsymbol u)\le1.$
For sufficiently large \(R>0\), consider \(K_R=\{\boldsymbol u:q\in\mathcal A,\ \|q\|_X\le R,\ \|S_h\|_Y\le R\}\).
Since \(\mu_q(\mathcal A)>0\) and the source hyperparameters have bounded prior ranges, \(K_R\) has uniformly positive prior probability for \(s_*\le S_{\mathrm{ref}}\le r\). 
By Lemma \ref{lem:forward-growth} and the estimate \eqref{lei}, the forward operator satisfies \(\|\mathcal H(q,S_h)\|_2\le M_R:=CR e^{CR}(1+R)^4\) on \(K_R\). Since \(\Gamma\succeq\epsilon I\) and \(\|\boldsymbol y\|_2\leq r\), we obtain  
\begin{equation}\label{eq:posterior-normalization}
Z_{\mathrm{full}}
\geq\int_{K_R}
e^{-\Phi(\boldsymbol u;\boldsymbol y,\Gamma)}
\,\mu_0(\mathrm d\boldsymbol u)\geq
\exp\left(-\frac{(r+M_R)^2}{2\epsilon}\right)
\mu_0(K_R)
\geq c_r>0.
\end{equation}
Thus, the full posterior and its marginal and pushforward distributions are well defined.

For the stability estimate, consider the square-root likelihood
\[
f_{\boldsymbol y,\Gamma}(\boldsymbol u)=\exp\left[-\frac14(\boldsymbol y-\mathcal H(q,S_h))^T\Gamma^{-1}(\boldsymbol y-\mathcal H(q,S_h))\right],
\]
where \(\boldsymbol y\in\mathbb R^{J^2}\) and \(\Gamma\succeq\epsilon I\). Set \(t=\|\Gamma^{-1/2}(\boldsymbol y-\mathcal H(q,S_h))\|_2\). Differentiation with respect to \(\boldsymbol y\) and \(\Gamma\) yields
\[
\|\nabla_{\boldsymbol y}f_{\boldsymbol y,\Gamma}\|_2\le\frac{t}{2\sqrt\epsilon}e^{-t^2/4}\le C_\epsilon,\qquad
|D_\Gamma f_{\boldsymbol y,\Gamma}[E]|\le\frac{t^2}{4\epsilon}e^{-t^2/4}\|E\|_{\mathrm{op}}\le C_\epsilon\|E\|_{\mathrm{op}},
\]
here \(E\) denotes a symmetric matrix perturbation. Since these bounds are uniform in \(\boldsymbol u\), the mean value theorem gives
\begin{equation}\label{eq:posterior-likelihood-lipschitz}
\|f_{\boldsymbol y,\Gamma}-f_{\boldsymbol y',\Gamma'}\|_\infty\le C_\epsilon\big(\|\boldsymbol y-\boldsymbol y'\|_2+\|\Gamma-\Gamma'\|_{\mathrm{op}}\big).
\end{equation}
By \eqref{log}, the log-uniform bounds of \(S_0\) and \(\sigma_S\) are proportional to \(S_{\mathrm{ref}}\). For either hyperparameter, its density has the form
$    h_{S_{\mathrm{ref}}}(x)
=
\frac{
\mathbf1_{[\alpha S_{\mathrm{ref}},\,\beta S_{\mathrm{ref}}]}(x)
}{
x\log(\beta/\alpha)
},
\  0<\alpha<\beta.$
A direct calculation gives
\begin{equation}\label{hsef}
    \int_0^\infty
\sqrt{
h_{S_{\mathrm{ref}}}(x)
h_{S_{\mathrm{ref}}'}(x)
}\,dx=
\left(
1-
\frac{
|\log S_{\mathrm{ref}}-\log S_{\mathrm{ref}}'|
}{
\log(\beta/\alpha)
}
\right)_+.
\end{equation}
% Let \(\mu_0'\) denote the joint prior associated with \(S_{\mathrm{ref}}'\). 
Let \(\mu_0'\) denote the joint prior associated with \(S_{\mathrm{ref}}'\). Since \(S_{\mathrm{ref}},S_{\mathrm{ref}}'\ge s_*>0\), we have \(|\log S_{\mathrm{ref}}-\log S_{\mathrm{ref}}'|\le s_*^{-1}|S_{\mathrm{ref}}-S_{\mathrm{ref}}'|\). The joint prior $\mu_0$ can be decomposed as
\[
\mu_0(dq,d\boldsymbol\vartheta_S,d\boldsymbol s)=\underbrace{\mu_q(dq)\,\pi_\ell(d\boldsymbol\ell)\,\mathcal N(d\boldsymbol s;0,\Gamma_S(\boldsymbol\vartheta_S))}_{\pi_1\;(\text{unchanged for fixed }S_0,\sigma_S)}\underbrace{h_{0,S_{\mathrm{ref}}}(S_0)h_{\sigma,S_{\mathrm{ref}}}(\sigma_S)\,dS_0\,d\sigma_S}_{\pi_2\;(\text{depends on }S_{\mathrm{ref}})}.
\]
For fixed \(S_0\) and \(\sigma_S\), \(\pi_1\) is the same in both prior constructions and satisfies
\[
\int\pi_1(dq,d\boldsymbol\ell,d\boldsymbol s\mid S_0,\sigma_S)=\int\mu_q(dq)\int\pi_\ell(d\boldsymbol\ell)\int\mathcal N(d\boldsymbol s;0,\Gamma_S(\boldsymbol\vartheta_S))=1.
\]
Hence, the Hellinger distance between the joint priors reduces to that between \(\pi_2\) and \(\pi_2'\left(S_{\mathrm{ref}}'\right)\):
\[
\begin{aligned}
d_{\mathrm{Hell}}^2(\mu_0,\mu_0')&=d_{\mathrm{Hell}}^2(\pi_2,\pi_2')\\&=1-\underbrace{\left(\int_0^\infty\sqrt{h_{0,S_{\mathrm{ref}}}(x)h_{0,S_{\mathrm{ref}}'}(x)}\,dx\right)}_{A_0}\underbrace{\left(\int_0^\infty\sqrt{h_{\sigma,S_{\mathrm{ref}}}(x)h_{\sigma,S_{\mathrm{ref}}'}(x)}\,dx\right)}_{A_\sigma}.
\end{aligned}
\]
By \eqref{hsef},
$d_{\mathrm{Hell}}^2(\mu_0,\mu_0')=1-A_0A_\sigma\le(1-A_0)+(1-A_\sigma)\le C_r|S_{\mathrm{ref}}-S_{\mathrm{ref}}'|.$
Therefore,
\begin{equation}\label{fan}
    d_{\mathrm{Hell}}(\mu_0,\mu_0')\le C_r|S_{\mathrm{ref}}-S_{\mathrm{ref}}'|^{1/2}.
\end{equation}

To combine the likelihood and prior estimates \eqref{fan}, let \(\lambda\) be a common dominating measure for \(\mu_0\) and \(\mu_0'\). For the two observation--covariance pairs, define \(F=\mathbf1_{\mathcal A}f_{\boldsymbol y,\Gamma}\sqrt{d\mu_0/d\lambda}\) and \(F'=\mathbf1_{\mathcal A}f_{\boldsymbol y',\Gamma'}\sqrt{d\mu_0'/d\lambda}\). By \eqref{eq:posterior-likelihood-lipschitz} and \eqref{fan}, \(\|F-F'\|_{L^2(\lambda)}\le C_r(\|\boldsymbol y-\boldsymbol y'\|_2+\|\Gamma-\Gamma'\|_{\mathrm{op}}+|S_{\mathrm{ref}}-S_{\mathrm{ref}}'|^{1/2})\). Since \(Z_{\mathrm{full}}=\|F\|_{L^2(\lambda)}^2\ge c_r\) by \eqref{eq:posterior-normalization}, the reverse triangle inequality yields
\[
d_{\mathrm{Hell}}\bigl(\mu_{\mathrm{full}}^{\mathfrak d},
                       \mu_{\mathrm{full}}^{\mathfrak d'}\bigr)\le\frac{\sqrt2}{\sqrt{c_r}}\|F-F'\|_{L^2(\lambda)}\le C_r\delta(\mathfrak d,\mathfrak d')^{1/2}.
\]
The marginal posterior is obtained by integrating out \(\boldsymbol s\). By Hellinger contraction, we have \[d_{\mathrm{Hell}}\bigl(\mu^{\mathfrak d},\mu^{\mathfrak d'}\bigr)\le C_r\delta(\mathfrak d,\mathfrak d')^{1/2}.\]

It remains to establish the Lipschitz stability of the joint posterior of \((q,S_h)\). By the finite element nodal expansion, \(\boldsymbol v:=(S_h(z_1),\ldots,S_h(z_{N_S}))^T=S_0\boldsymbol1+\boldsymbol s\). Introduce the normalized hyperparameters \(\widetilde{\boldsymbol\vartheta}_S=(\widetilde S_0,\widetilde\sigma_S,\ell_1,\ldots,\ell_d)\) where \(\widetilde S_0=S_0/S_{\mathrm{ref}}\) and \(\widetilde\sigma_S=\sigma_S/S_{\mathrm{ref}}\). Moreover,
\begin{equation}\label{zhengtai}
    \boldsymbol v\mid\widetilde{\boldsymbol\vartheta}_S\sim\mathcal N\left(S_{\mathrm{ref}}\widetilde S_0\boldsymbol1,\ S_{\mathrm{ref}}^2\Gamma_S(\widetilde{\boldsymbol\vartheta}_S)\right).
\end{equation}
Let \(g_{S_{\mathrm{ref}}}\) denote the Gaussian density of \eqref{zhengtai} for fixed \(\widetilde{\boldsymbol\vartheta}_S\). Since the hyperparameter ranges are compact and \(\Gamma_S(\widetilde{\boldsymbol\vartheta}_S)\) is uniformly positive definite, differentiation with respect to \(S_{\mathrm{ref}}\) yields the uniform bound:
\[
\left\|\partial_{S_{\mathrm{ref}}}\sqrt{g_{S_{\mathrm{ref}}}}\right\|_{L^2}^2=\frac{2N_S+\widetilde S_0^2\boldsymbol1^T\Gamma_S(\widetilde{\boldsymbol\vartheta}_S)^{-1}\boldsymbol1}{4S_{\mathrm{ref}}^2}\le C_r.
\]
By the mean value theorem, \(\|\sqrt{g_{S_{\mathrm{ref}}}}-\sqrt{g_{S_{\mathrm{ref}}'}}\|_{L^2}\le C_r|S_{\mathrm{ref}}-S_{\mathrm{ref}}'|\). Integrating over the fixed prior of \((q,\widetilde{\boldsymbol\vartheta}_S)\) and marginalizing the hyperparameters gives
\begin{equation}\label{qiuqiu}
    d_{\mathrm{Hell}}(T_\#\mu_0,T_\#\mu_0')\le C_r|S_{\mathrm{ref}}-S_{\mathrm{ref}}'|.
\end{equation}
Since the likelihood \(\mathbf 1_{\mathcal A}(q)e^{-\Phi(\boldsymbol u;\boldsymbol y,\Gamma)}\) depends only on \((q,S_h)\), the posterior \(\Pi_{q,S_h}^{\mathfrak d}\) is obtained from \(T_\#\mu_0\) using the same weight and normalizing constant \(Z_{\mathrm{full}}\). Combining  \eqref{qiuqiu}, \eqref{eq:posterior-likelihood-lipschitz} and \eqref{eq:posterior-normalization}, following the argument for the full posterior, we get 
$d_{\mathrm{Hell}}\left(
\Pi_{q,S_h}^{\mathfrak d},
\Pi_{q,S_h}^{\mathfrak d'}
\right)\le C_r\delta(\mathfrak d,\mathfrak d')$, which completes the proof. 
% Since
% $Z_{\mathrm{full}}(y)=\|f_y\|_{L^2(\mu_0)}^2$,
% the reverse triangle inequality and \eqref{eq:posterior-normalization}, \eqref{eq:posterior-likelihood-lipschitz} imply
% \[
%  d_{\mathrm{Hell}}(\mu_{\mathrm{full}}^y, \mu_{\mathrm{full}}^{y'}) \le \frac{\sqrt{2}}{\sqrt{c_r}} \|f_y - f_{y'}\|_{L^2(\mu_0)} 
% \le C_r\|y-y'\|_2.
% \]
% Finally, the Gaussian marginalization in \autoref{Bayesian Inversion} gives
% \[
% \mu^y=P_\#\mu_{\mathrm{full}}^y,
% \qquad \text{where}\quad
% P(q,\boldsymbol{\vartheta}_S,\boldsymbol s)
% :=(q,\boldsymbol{\vartheta}_S).
% \]
% By the contraction property of the Hellinger distance under measurable mappings,
% \[
% d_{\mathrm{Hell}}(\mu^y,\mu^{y'})
% \leq
% d_{\mathrm{Hell}}(\mu_{\mathrm{full}}^y,\mu_{\mathrm{full}}^{y'})
% \leq C_r\|y-y'\|_2.
% \]

\end{proof}

\section{Additional numerical experiments with non-star-shaped obstacles}\label{appendixa}
To examine the method beyond the star-shaped setting, we consider S- and M-shaped obstacles. Their boundaries are parametrized by Fourier expansions of the Cartesian coordinates, truncated at degree eight, giving 34 shape coefficients including constant terms. The source intensity is discretized using 450 nodal basis functions, and \(M=5000\) source realizations are used. The Hessian-informed method is applied here with three independent MCMC chains, each consisting of 20,000 iterations with the first 5,000 discarded as burn-in.

\begin{figure}[htbp]
        \centering
 \includegraphics[width=\linewidth]{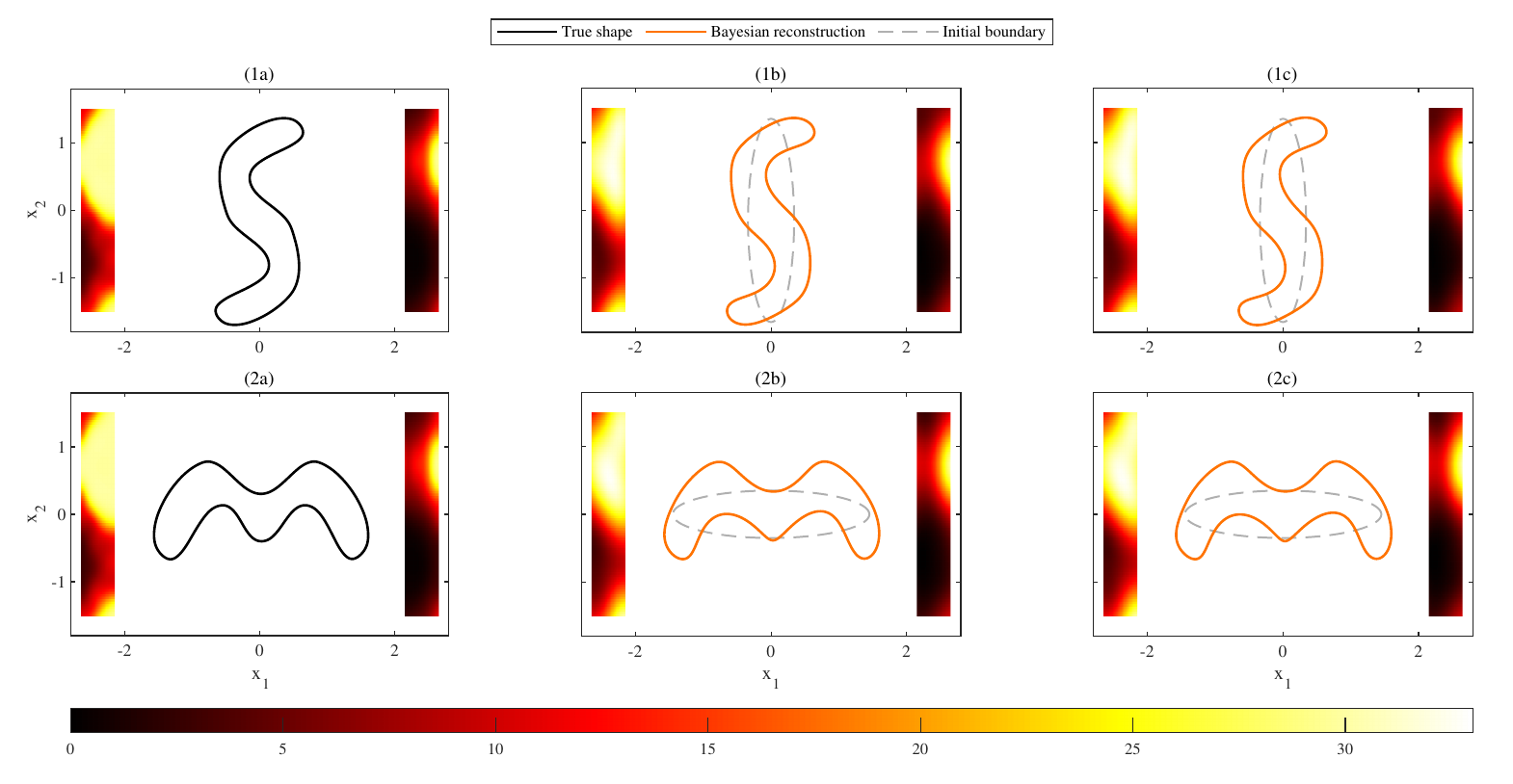}
        \caption{Joint reconstruction of non-star-shaped obstacles and source intensities. (1a)--(1c): S-shaped obstacle; (2a)--(2c): M-shaped obstacle. Left column: true configurations; middle column: Hessian-informed posterior means; right column: pCN-MCMC posterior means. Black solid curves: true boundaries; orange solid curves: reconstructed boundaries; gray dashed curves: initial boundaries.}
        \label{SM}
    \end{figure}

\autoref{SM} presents the reconstructed obstacle boundaries and source intensities. The numerical results show that both methods capture their main boundary structures and recover the spatial variations of the source intensities. The sampling diagnostics, however, indicate slow mixing for both methods.  For the shape coefficients, the Hessian-informed method yields minimum bulk-ESS values of 4.53 and 5.42, compared with 3.39 and 3.43 for pCN-MCMC, while the maximum \(\widehat R\) values decrease from 3.097 and 2.910 to 1.774 and 1.524, respectively. The source intensity diagnostics also indicate insufficient mixing for both methods.

A possible contributor to the slow mixing is the freedom of the boundary parametrization, i.e., different coefficient vectors can represent the same physical boundary. Such shifts change the Cartesian Fourier coefficients while leaving the physical boundary unchanged. In both examples, an auxiliary test showed that the local quadratic approximation substantially overstated the posterior variation along these shifts.  These observations motivate further study of how boundary parametrization affects posterior mixing in the joint passive inversion of general non-star-shaped obstacles.
%%%%%%%%%%%%%%%%%%%%%%%%%%%%%%%%%%%%%%%%%%%%%%%%%%%%%%%%%%%%%%%%

%%%%%%%%%%%%%%%%%%%%%%%%%%%%%%%%%%%%%%%%%%%%%%%%%%%%%%%%%%%%%%%%%%%%%%%

%%%%%%%%%%%%%%%%%%%%%%%%%%%%%%%%%%%%%%%%%%%%%%%%%%%%%%%%%%%%%%

\section*{Acknowledgments}
  The authors are grateful to Dr. Yunwen Yin of Southeast University for helpful discussions. We would like to thank the Center for High Performance Computing at Shanghai Jiao Tong University for the provision of Siyuan-1 cluster, which supported the computational work conducted in this study.

 \section*{Data  Availability}
No external datasets were used in this study. All numerical data were generated synthetically as described in the paper.

% \[
% \ell_{\mathrm{est}}=2\sqrt{B_{\mathrm{fit}}},\quad\sigma_{\mathrm{est}}^{2}=\frac{\ell_{\mathrm{est}}}{\sqrt{\pi}}e^{A_{\mathrm{fit}}},
% \]
% With the true parameters $(\sigma^\ast,\ell^\ast)$, the above calculation gives
% \[
% \ell^\ast=2\sqrt{B^\ast},\quad{\sigma^{\ast}}^{2}=\frac{\ell^\ast}{\sqrt{\pi}}e^{A^\ast}
% \]
% Consider the mapping
% \[
% \begin{aligned}
% \mathcal{G}:(\sigma,\ell)\mapsto(A,B),\quad & A=\log \left(\sqrt{\pi}\frac{\sigma^{2}}{\ell}\right), & B=\frac{\ell^{2}}{4}.
% \end{aligned}
% \]
% Clearly, $\mathcal{G}$ is a continuous map. According to the given condition, the parameter pairs $(\sigma^\ast,\ell^\ast),(\sigma_{\mathrm{est}},\ell_{\mathrm{est}})$ are assumed to lie in the compact set 
% \[
% K=[\sigma_{\mathrm{min}},\sigma_{\mathrm{max}}]\times[\ell_{\mathrm{min}},\ell_{\mathrm{max}}]\subset(0,\infty)^2
% \]
% By the continuity of $\mathcal{G}$ and the Heine--Borel theorem, its image $K_{AB}:=\mathcal{G}(K)$ is also a compact set, thus $(A_{\mathrm{fit}},B_{\mathrm{fit}})=\mathcal{G}(\sigma_{\mathrm{est}},\ell_{\mathrm{est}})$ and $(A^\ast,B^\ast)=\mathcal{G}(\sigma^\ast,\ell^\ast)$ lie in  $K_{AB}$. For $\mathcal{G}^{-1}$ defined as
% \[
% \mathcal{G}^{-1}:\left.(A,B)\mapsto(\sigma,\ell),\quad\right.\quad\ell=2\sqrt{B},\quad\sigma=\left(\frac{e^A}{\sqrt{\pi}\ell}\right)^{1/2},
% \]

%\subsection{Causal extension of FI-PINNs} \label{ACeq}

\bibliographystyle{amsplain}

\end{document}